\documentclass{amsart}

\usepackage{extpfeil}
\usepackage{tikz-cd}
\usepackage{hyperref}

\newcommand{\OO}{\mathcal{O}}
\newcommand{\PP}{\mathbb{P}}
\newcommand{\EE}{\mathcal{E}}
\newcommand{\FF}{\mathcal{F}}

\newcommand{\Pn}{\mathbf{P}}
\newcommand{\id}{\mathrm{id}}

\newcommand{\sym}{\operatorname{Sym}} 

\newcommand{\hT}{\mathrm{h}_T}
\newcommand{\hG}{\mathrm{h}_G}
\newcommand{\Gvar}{G\text{-Var}}

\newcommand{\cg}[1]{\mathcal{#1}}

\theoremstyle{plain}
\newtheorem{lem}{Lemma}[section]
\newtheorem{cor}[lem]{Corollary}
\newtheorem{thm}[lem]{Theorem}
\newtheorem{prop}[lem]{Proposition}
\theoremstyle{definition}
\newtheorem{ex}[lem]{Example}
\newtheorem{rem}[lem]{Remark}

\title[Hyperplane decomposition for equivariant motives]{A hyperplane decomposition formula for equivariant oriented motives}
\author{Evan Marth}
\address{(Evan Marth) Fakult\"at f\"ur Mathematik, Universit\"at Duisburg-Essen, Thea-Leymann-Str.~9, 45127 Essen, Germany}
\email{evan.marth@uni-due.de}

\author{Rui Xiong}
\address{(Rui Xiong) Department of Mathematics, University of Michigan, Ann Arbor, MI 48109, USA}
\email{xiongrui@umich.edu}
\urladdr{https://cubicbear.github.io}

\author{Kirill Zainoulline}
\address{(Kirill Zainoulline) Department of Mathematics and Statistics, University of Ottawa, 150 Louis-Pasteur, Ottawa, ON, K1N 6N5, Canada}
\email{kirill@uottawa.ca}
\urladdr{https://kirillmath.ca}
\thanks{The third author was partially supported by NSERC Discovery grant RGPIN-2022-03060.}
\date{\today}

\begin{document}

\begin{abstract}
Let \(G\) be a smooth linear algebraic group over a field \(F\) acting on a smooth projective variety \(B\) with a \(G\)-linearized ample line bundle. Let \(\EE\) be a \(G\)-equivariant vector bundle of rank \(r+1\) on \(B\), and let \(Y\subset\PP(\EE)\) be the hyperplane section defined by a transverse \(G\)-invariant section of \(\EE^\vee\) with zero locus \(Z\). We prove that the \(G\)-equivariant motive of \(Y\) for the Borel construction of an oriented cohomology theory decomposes as \[M_G(Y)\simeq\bigoplus_{a=0}^{r-1}M_G(B)(a)\oplus M_G(Z)(r).\] This is an equivariant oriented counterpart of Manin's blow-up formula and extends the Cayley trick of Jiang for Chow motives. As an application, we obtain the motivic decompositions of hyperplane sections of twisted Milnor hypersurfaces, with the middle summand identified as a Tate twist of a motive of a finite étale scheme. We also obtain equivariant decompositions for nonsplit groups, including spin groups of algebras with orthogonal involution and anisotropic groups of exceptional type.
\end{abstract}

\subjclass[2020]{Primary 14C15; Secondary 14C25, 14F42, 14L30, 14M15, 55N22}
\keywords{Oriented cohomology theory, equivariant motive, algebraic cobordism, Cayley trick, hyperplane section, projective bundle, Milnor hypersurface, Rost nilpotence}

\maketitle

\section{Introduction}

Let \(B\) be a smooth projective variety over a field \(F\), and let
\(
C \subset B
\)
be a smooth closed subvariety of codimension \(c\ge1\). Denote by
\(
\widetilde B = \operatorname{Bl}_C(B)
\)
the blow-up of \(B\) along \(C\). Then Manin's formula \cite[\S9]{Ma68} gives a decomposition of the Chow motive of \(\widetilde B\) in terms of the motives of \(B\) and \(C\):
\begin{equation}\label{eq:form}
M(\widetilde B)
\simeq
M(B)\oplus \bigoplus_{a=1}^{c-1} M(C)(a).
\end{equation}
Geometrically, the additional summands arise from the exceptional divisor
\(
E=\mathbb{P}(N_{C/B}),
\)
which is a projective bundle over \(C\). The morphisms realizing the decomposition are constructed using pull-backs, push-forwards, and powers of the first Chern class of the tautological line bundle on the exceptional divisor. 

We work with oriented cohomology in the sense of Levine and Morel
\cite{LM07}, with the additional localization hypothesis \textup{(Loc)}
of Section~\ref{sec:prelim}. For background on oriented theories and
their motives see \cite{Pa03,NZ06}, and for equivariant versions see
\cite{HML13,CZZ,CNZ}. Our formula concerns a relative hyperplane
section and specializes to \eqref{eq:form} for a codimension-two
centre cut out by a transverse section of a rank-two bundle.

Namely,
let \(G\) be a smooth linear algebraic group over \(F\) acting on \(B\) with a $G$-linearized ample line bundle. Let the \(G\)-equivariant bundle \(\mathcal E\) have rank \(r+1\) on \(B\). A transverse invariant section of \(\mathcal E^\vee\) cuts out \(Z\subset B\) in codimension \(r+1\) and defines a hyperplane section \(Y\subset\mathbb P(\mathcal E)\). Our main result Corollary~\ref{cor:equivariant-psi-isomorphism} gives the decomposition of $G$-equivariant $\mathrm{h}$-motives
\begin{equation}\label{eq:formd}
M_G(Y)\simeq M_G(Z)(r)\oplus \bigoplus_{a=0}^{r-1} M_G(B)(a).
\end{equation}
For the Chow theory and the trivial group, \eqref{eq:formd} is the motivic form of the Cayley trick of Jiang \cite[Thm.~3.1, Cor.~3.4]{Ji23}. The Cayley trick relates the geometry of the zero locus of a regular section of a vector bundle to that of a hypersurface in its projectivization (see \cite[\S2.3]{JL18}); on the level of derived categories the corresponding semiorthogonal decomposition is due to Orlov \cite[Prop.~2.10]{Or06}. Our proof follows the same pattern as that of \cite{Ji23}, which in turn follows the blow-up argument of \cite[\S6.7]{Fu84}.

We provide several new examples of motivic decompositions.

In Section~\ref{sec:motives} we apply \eqref{eq:formd} to the following situations:
\begin{itemize}
\item a quadric \(Q\) cut out inside \(\PP^N\), where an anisotropic \(Q\) gives a non-Tate summand of \(M(Y)\) (Example~\ref{rem:quadric-summand});
\item the diagonal of \(\mathrm{SB}(D)\times\mathrm{SB}(D)\) for a division algebra \(D\) of prime degree, equivariant for \(\mathrm{PGL}_1(D)\) (Example~\ref{ex:twisted-incidence-dec});
\item hyperplane sections of twisted Milnor hypersurfaces, where we identify all summands of the decomposition of \cite{XZ24} and extend the formula of \cite{Ma25}; in the split case we also obtain an explicit basis of \(\hT(Y)\) over \(\hT(\mathrm{pt})\) (Example~\ref{ex:milnor-dec} and Remark~\ref{rem:milnor-equivariant});
\item the Cayley Grassmannian of an octonion algebra, equivariant for its automorphism group of type \(G_2\) (Example~\ref{ex:cayley-dec});
\item hyperplane sections of families of planes attached to groups of types \(D\), \(F_4\) and \(E_6\) (Example~\ref{ex:planes-dec});
\item the infinitesimal action of groups of types \(E_7\) and \(E_8\) on the Freudenthal variety and the adjoint variety of type \(E_8\), respectively (Example~\ref{ex:exceptional-action-dec}).
\end{itemize}

Finally, for integral Chow motives we show that strong Rost nilpotence
passes from \(B\) and \(Z\) to \(Y\) (Corollary~\ref{cor:RN}).
For the twisted Milnor examples this recovers \cite[Thm.~4]{CMZ}
without the generic-point argument used there.

The paper is organized as follows. In Section~\ref{sec:setup} we introduce the geometric setup: the bundle \(\EE\) on \(B\), the invariant section with zero locus \(Z\), and the hyperplane section \(Y\subset\PP(\EE)\), together with several examples. In Section~\ref{sec:prelim} we recall the Borel construction of equivariant oriented cohomology and the properties we need. In Section~\ref{sec:hyperplane} we compute the equivariant oriented cohomology of \(Y\) (Theorem~\ref{prop:equivariant-chow-computations}). In Section~\ref{sec:motives} we construct the category of equivariant motives, prove the decomposition \eqref{eq:formd}, and apply it to the examples and to the strong Rost nilpotence principle.

\noindent
{\bf AI Disclosure.} All concepts and proofs written in this paper are those of the authors. 
This paper was verified, edited and polished with the assistance of AI tools (GPT-6.3 Astra and Claude Fable 5.2). 

\section{The geometric setup}\label{sec:setup}

Throughout, a linear algebraic group is a smooth affine group of finite type
over \(F\). Neither connectedness nor splitness is required. Varieties may
be disconnected. We work in pure dimension, treating different dimensions
separately on the corresponding invariant open and closed subschemes.
Let \(G\) be such a group and \(B\) a smooth projective \(G\)-variety
admitting a \(G\)-linearized ample line bundle. For connected \(G\)
a positive power of any ample line bundle on \(B\) is linearizable
by normality \cite[Thm.~2.14]{Br15}. Further, let \(r\ge 0\), and let \(\EE\) be a \(G\)-equivariant locally free sheaf of rank \(r+1\) on \(B\). Set
\(
X = \PP(\EE)
\)
endowed with the induced \(G\)-action, and let \(\pi \colon X \to B\) denote the natural \(G\)-equivariant projection. Here \(\PP(\EE)\) denotes the projective bundle of lines in \(\EE\), so that \(\pi_*\OO_X(1)=\EE^\vee\). In the notation of \cite{Ji23}, where projective bundles are taken in Grothendieck's convention, our \(X\) is \(\PP(\EE^\vee)\), and \(\EE^\vee\) plays the role of Jiang's bundle of rank \(r+1\).

We consider \(G\)-invariant sections
\[
s \in \mathrm{H}^0(B,\EE^{\vee})^G \simeq \mathrm{H}^0(X,\OO_X(1))^G,
\]
i.e.\ \(s\colon \EE\to\OO_B\) is a morphism of \(G\)-equivariant sheaves, where \(\OO_B\) carries the trivial \(G\)-equivariant structure,
such that \(s\) is transverse to the zero section. Thus its zero locus
\(
Z \subset B
\)
is a smooth \(G\)-stable closed subvariety of codimension \(r+1\) (we allow \(Z=\emptyset\), in which case \(Y\) below is a projective bundle for \(r>0\) and is empty for \(r=0\)). The induced \(G\)-equivariant section of \(\OO_X(1)\) defines a \(G\)-invariant divisor 
\(
Y \subset X,
\)
which is smooth. Indeed, \(Y_U\) is a projective bundle over \(U\) (see below), and near a point \(z\in Z\) we may write \(s=(f_0,\ldots,f_r)\) in a local trivialization, so that \(Y\) is given by \(\sum_k f_k y_k=0\); its differential at a point \((z,[y])\) is \(\sum_k y_k\,df_k(z)\neq 0\), since \(df_0(z),\ldots,df_r(z)\) are linearly independent.

Write \(u:Z\hookrightarrow B\) for the inclusion and \(U=B\setminus Z\). Let
\[Y_U=Y\times_B U,\qquad Y_Z=Y\times_B Z\]
denote the respective restrictions. Write \(g:Y_Z\to Z\) for the projection.
Consider the $G$-equivariant subsheaf
\[\FF := \ker\bigl(\EE \xrightarrow{s} \OO_B\bigr)\subset \EE.\]
Since \(s\) is surjective over \(U\), the sheaf \(\FF|_U\) is locally free of rank \(r\). Along \(Z\) the section \(s\) vanishes, so the fibre of \(Y\) over a point of \(Z\) is the whole fibre of \(X\). (For \(r\ge 2\) the sheaf \(\FF\) is not locally free along \(Z\); for \(r=1\) it is the line bundle \(\det\EE\).) We then have
\[
Y_U =\PP(\FF|_U),\qquad 
Y_Z=X\times_B Z=\PP(\EE|_Z).\]
Thus \(Y_U\to U\) is a \(\PP^{r-1}\)-bundle for \(r\ge1\) (and \(Y_U=\emptyset\) for \(r=0\)) and \(Y_Z\to Z\) is a \(\PP^{r}\)-bundle. Equivalently, as in \cite[\S3.1]{Ji23}, \(Y=\operatorname{Proj}\sym(\mathcal G)\) with \(\mathcal G=\operatorname{Coker}\bigl(\OO_B\xrightarrow{s}\EE^\vee\bigr)\), and \(Y_Z=\operatorname{Proj}\sym(N_{Z/B})\) is the projectivization of the normal bundle \(N_{Z/B}=\EE^\vee|_Z\) in Grothendieck's convention, i.e.\ \(Y_Z=\PP(\EE|_Z)\) in our notation.

\begin{ex} 
If $r=0$, then $\EE$ is a line bundle, $X=B$ and $Y=Z$, so the case is trivial. 

If $r=1$, then $Y=\mathrm{Bl}_Z(B)$ is the blow-up of $B$ along a centre of codimension $2$.
Indeed, the Koszul complex identifies \(\mathcal G\) with
\(\mathcal I_Z\otimes\det(\EE^\vee)\), and the ideal of a regular
sequence is of linear type. Thus its symmetric algebra gives the same
relative Proj as its Rees algebra, equivariantly.
The first case not covered by the blow-up is $r=2$, which requires $\dim B\geq 3$ to have $Z\neq\emptyset$.

In this example take \(G=T=\mathbb{G}_m\), and let
\(
B=\mathbb{P}^3_F
\)
with \(T\)-action
\[
t\cdot [x_0:x_1:x_2:x_3]
=
[x_0:t x_1:t x_2:t x_3].
\]
Consider the \(T\)-equivariant vector bundle
\(
\mathcal E=\mathcal O_{\mathbb P^3}(-1)^{\oplus 3}.
\)
Then \(\mathcal E\) is locally free of rank \(3\), so \(r=2\), and
\(
\mathcal E^\vee
=
\mathcal O_{\mathbb P^3}(1)^{\oplus 3}.
\)
Choose the \(T\)-equivariant section
\[
s=(x_1,x_2,x_3)\in H^0(B,\mathcal E^\vee).
\]
Since \(x_1,x_2,x_3\) have the same \(T\)-weight, after twisting the \(T\)-linearization of \(\mathcal E\) by a character we may assume that \(s\) is \(T\)-invariant (see Remark~\ref{rem:invariant}).
Its zero locus is
\[
Z=\{x_1=x_2=x_3=0\}
=
\{[1:0:0:0]\},
\]
which is a smooth \(T\)-fixed point of codimension \(3=r+1\).

Set
\(
X=\mathbb P(\mathcal E)
\xrightarrow{\pi}
B.
\)
Since tensoring a vector bundle by a line bundle does not change the associated projective bundle,
\(
X\simeq \mathbb P^3\times \mathbb P^2.
\)
Let \([y_1:y_2:y_3]\) denote homogeneous coordinates on the \(\mathbb P^2\)-factor. The section \(s\) induces a section of \(\mathcal O_X(1)\), defining a divisor
\(
Y\subset X
\)
given by the equation
\[
x_1y_1+x_2y_2+x_3y_3=0.
\]

The divisor \(Y\) is smooth and \(T\)-invariant. Over the open subset
\(
U=B\setminus Z,
\)
the restriction
\(
Y_U
\)
is a \(\mathbb P^1\)-bundle over \(U\). Indeed, if
\(
\mathcal F=\ker(\mathcal E\to \mathcal O_B),
\)
then
\(
Y_U\simeq \mathbb P(\mathcal F|_U).
\)
Over the point \(Z\), the section \(s\) vanishes identically, and hence
\[
Y_Z=X\times_B Z\simeq \mathbb P^2.
\]
Thus \(Y\) interpolates between a \(\mathbb P^1\)-bundle over \(U\) and a \(\mathbb P^2\)-fiber over the zero locus \(Z\) of \(s\).
\end{ex}

\begin{ex}\label{ex:flag-coordinate}
Let
\(
B=\mathrm{SL}_3/B_0
\)
be the complete flag variety of type \(A_2\), where \(B_0\subset\mathrm{SL}_3\) is the Borel subgroup of upper triangular matrices. We realize it as the incidence variety of dimension 3
\[
B=\{([x_0:x_1:x_2],[y_0:y_1:y_2])\in \mathbb P^2\times (\mathbb P^2)^\vee
\mid x_0y_0+x_1y_1+x_2y_2=0\}.
\]
Let
\[
L_1=\mathcal O_B(1,0),\qquad
L_2=\mathcal O_B(1,0),\qquad
L_3=\mathcal O_B(0,1),
\]
and set
\[
\mathcal E=L_1^{-1}\oplus L_2^{-1}\oplus L_3^{-1}.
\]
Then \(\mathcal E\) has rank \(3\), so \(r=2\).
Consider the section
\[
s=(x_1,x_2,y_1)\in H^0(B,\mathcal E^\vee)
=
H^0(B,L_1\oplus L_2\oplus L_3).
\]
Its zero locus is given by
\[
x_1=x_2=y_1=0.
\]
Hence \(x=[1:0:0]\). The incidence equation then gives
\(
y_0=0,
\)
and since \(y_1=0\), we obtain
\(
y=[0:0:1].
\)
Thus
\[
Z=\{([1:0:0],[0:0:1])\}
\]
is a single point. In particular, \(Z\) is smooth of codimension \(3=r+1\).

Let \(T\subset\mathrm{SL}_3\) be the standard maximal torus. All the line bundles are \(T\)-equivariant, and the coordinate sections are eigenvectors for~\(T\).
Twisting the linearizations of \(L_1,L_2,L_3\) separately by suitable characters (so that \(L_1=L_2\) as line bundles, but with different linearizations), the section \(s\) becomes \(T\)-invariant (see Remark~\ref{rem:invariant}),
and this gives a \(T\)-equivariant example with \(B=\mathrm{SL}_3/B_0\).
\end{ex}

\begin{ex}[A twisted incidence correspondence]\label{ex:twisted-incidence}
Let \(D\) be a central division algebra of prime degree \(p\ge3\) over \(F\).
The anisotropic group \(G=\mathrm{PGL}_1(D)\) acts by conjugation on
\(S=\mathrm{SB}(D)\), the variety of right ideals of reduced dimension one.
Give \(B=S\times S\) the diagonal action. Write \(\mathcal I_1,\mathcal I_2\)
for the pullbacks of the tautological right ideal to \(B\), and put \(D_B=D\otimes_F\OO_B\).
The composite
\[
s\colon\mathcal I_1\hookrightarrow D_B\twoheadrightarrow D_B/\mathcal I_2
\]
is a \(G\)-invariant section of \(\EE^\vee=\mathcal Hom_{D_B}(\mathcal I_1,D_B/\mathcal I_2)\).
Over a splitting field \(K\), write \(D_K=\operatorname{End}(V)\).
At a pair of lines \((L_1,L_2)\), the bundle and section identify with
\(\operatorname{Hom}(L_1,V/L_2)\) and the natural map \(L_1\to V/L_2\).
In a common affine chart, take generators \((1,u)\) and \((1,v)\) of the two lines.
The entries of the section are the \(p-1\) coordinates of \(u-v\).
Thus \(\EE^\vee\) has rank \(p-1\) and \(s\) cuts out the diagonal \(Z=\Delta_S\)
transversely, as can be checked over \(K\).

Write \(X_D(d_1,\ldots,d_k)\) for the variety of flags of right ideals of reduced
dimensions \(d_1,\ldots,d_k\), as in \cite[\S\S4.1--4.2]{CPSZ06}.
The associated hyperplane section admits a \(G\)-equivariant identification
\[
Y\simeq X_D(1,p-1)\times_{X_D(p-1)}X_D(1,p-1),
\]
where each projection remembers the larger ideal. Indeed, over \(K\) a line in
\(\EE_{(L_1,L_2)}\) is represented by a nonzero map \(\phi\colon V/L_2\to L_1\),
up to scalar. Its kernel lifts to a hyperplane \(H\subset V\) containing \(L_2\),
and the equation of \(Y\) is precisely \(L_1\subset H\). Conversely, \(H\)
determines the line \(\operatorname{Hom}(V/H,L_1)\) in \(\EE_{(L_1,L_2)}\).
These constructions are \(\mathrm{PGL}(V)\)-equivariant and descend to \(F\).

The split variety of triples \((L_1,L_2,H)\) occurs in the composition of the
projective Radon correspondence with its transpose \cite[\S5.1, diagram~(8)]{PS23}.
Its projection to the ordered pair of lines has geometric fibre \(\PP^{p-3}\)
off the diagonal and \(\PP^{p-2}\) on the diagonal. Example~\ref{ex:twisted-incidence-dec}
gives the corresponding decomposition over \(F\).
\end{ex}

\begin{rem}\label{rem:incidence-degree-three}
Take \(p=3\) in Example~\ref{ex:twisted-incidence} and pass to a splitting
field. Then \(Y\) parametrizes triples \((x_1,x_2,\ell)\) consisting of
two ordered points of \(\PP^2\) and a line containing them. Away from the
diagonal, \(\ell\) is the unique line joining the two points. The rational
map sending the pair to this line is given by the \(2\times2\) minors of
their homogeneous coordinates. These minors generate the ideal sheaf of the
diagonal, so the closure of the graph is
\(Y\simeq\operatorname{Bl}_{\Delta}(\PP^2\times\PP^2)\).
Its exceptional divisor parametrizes pairs \((x,\ell)\) with \(x\in\ell\);
it is the complete flag variety \(\mathrm{Fl}(1,2;3)\) used as the base
in Example~\ref{ex:flag-coordinate}. On that base the rank-three section
\((x_1,x_2,y_1)\) cuts out a single flag. Thus the two constructions share
the flag variety, which occurs as the base in one and the exceptional
divisor in the other.
\end{rem}

\begin{ex}[Hyperplane sections of twisted Milnor hypersurfaces, cf.\ \cite{XZ24}]\label{ex:milnor}
Let \(n\ge 3\), assume that \(F\) contains a primitive \(n\)-th root of unity \(\zeta\), choose \(a\in F^\times\) such that \(L=F(\sqrt[n]{a})\) is a cyclic extension of degree \(n\), and let \(b\in F^\times\). Consider the cyclic algebra
\[
A=F\langle u,v\rangle/\bigl(u^n=a,\ v^n=b,\ uv=\zeta vu\bigr)
\]
of degree \(n\), and let \(B=\mathrm{SB}(A)\) be its Severi--Brauer variety of right ideals \(I\subset A\) of reduced dimension \(1\). Identify \(L=F[u]\subset A\). We take \(G=T\), where
\[
T=(\operatorname{Res}_{L/F}\mathbb G_m)/\mathbb G_m\ \subset\ \mathrm{PGL}_1(A)
\]
is a maximal torus by \cite[Prop.~6.1.6]{CTS21}. It acts by left
multiplication on right ideals, splits over \(L\) and has dimension \(n-1\).
It is anisotropic over \(F\): its rational cocharacter space is the
permutation space on the embeddings of \(L\) modulo the diagonal, and
transitivity of the Galois action leaves no invariant vector in this quotient.
For the equivariant structures on the ideal bundles and their quotients
we use conjugation on \(A\). It induces the indicated action on ideals
and transports right \(A\)-linear maps to right \(A\)-linear maps.
Denote by \(\mathcal I\subset A_B\) the tautological bundle and set
\[
\EE:=\operatorname{Hom}_{A}(A_B/\mathcal I,\mathcal I),\qquad \EE^\vee=\operatorname{Hom}_A(\mathcal I,A_B/\mathcal I)=\mathcal{T}_B,
\]
where the duality is induced by composition and
\(\operatorname{End}_{A_B}(\mathcal I)=\OO_B\).
The pairing is perfect by passage to a splitting field, where it pairs
maps from a line to its quotient with maps in the opposite direction.
Thus \(\EE\) has rank \(n-1\), so that \(r=n-2\). By \cite[\S2.1, Lem.~2.1]{XZ24}, \(X=\PP(\EE)\) is the inner twisted Milnor hypersurface
\(
X=\{I_1\subset I_{n-1}\subset A\}
\)
of flags of right ideals of reduced dimensions \(1\) and \(n-1\), with \(\pi(I_1\subset I_{n-1})=I_1\) and \(\OO_X(1)=\operatorname{Hom}_A(\mathcal I_1,A_X/\mathcal I_{n-1})\).

Left multiplication by \(u\) defines a section \(s\in \mathrm{H}^0(B,\EE^\vee)\), \(s_I\colon I\hookrightarrow A\xrightarrow{u\cdot}A\to A/I\). The induced section of \(\OO_X(1)\) is \(I_1\to A\xrightarrow{u\cdot}A\to A/I_{n-1}\), so its zero locus is
\[
Y=\{(I_1\subset I_{n-1})\in X : uI_1\subset I_{n-1}\},
\]
which is exactly the smooth hyperplane section of \cite[\S1.2, Lem.~2.3]{XZ24}, and \(Z=\{I\in B : uI\subset I\}\).

The section is \(T\)-invariant. Indeed, \(g\in A^\times\) transports the
vector field defined by \(u\) to the one defined by \(gug^{-1}\), and
\(L^\times\) centralizes \(u\). In fact \(T\) is its full stabilizer in
\(\mathrm{PGL}_1(A)\). Two elements define the same vector field precisely
when their difference is scalar, as one sees on projective space after
splitting \(A\). If \(gug^{-1}-u=c\,1\), taking reduced traces gives
\(nc=0\), hence \(c=0\). The centralizer of \(u\) in \(A\) is the maximal
subfield \(F[u]\). The cyclic generator \(v\) also preserves \(Y\), since
\(vuv^{-1}=\zeta^{-1}u\), but scales its defining section by \(\zeta^{-1}\).

To check that \(s\) is regular and to identify \(Z\), we pass to \(L\). By \cite[\S3.2]{XZ24} there is an isomorphism \(A_L\simeq M_n(L)\) sending \(u\) to \(\mathrm{diag}(\alpha,\zeta\alpha,\ldots,\zeta^{n-1}\alpha)\), \(\alpha=\sqrt[n]{a}\). Then \(B_L\simeq\PP^{n-1}_L\), \(\EE^\vee_L\simeq\mathcal{T}_{\PP^{n-1}_L}\), and \(s_L\) is the vector field induced by this diagonal matrix. In the affine chart around the \(k\)-th coordinate point it reads \(\sum_{i\neq k}(\zeta^{i-1}-\zeta^{k-1})\alpha\, t_i\,\partial/\partial t_i\). Since the eigenvalues are pairwise distinct, its zeros are exactly the \(n\) coordinate points, and each zero is non-degenerate. Hence \(s\) is regular and \(Z\) is a finite étale \(F\)-scheme of degree \(n\). By \cite[Lem.~3.3, Cor.~3.4]{XZ24}, \(\mathrm{Gal}(L/F)\) acts on \(Z(L)\) through the cyclic permutation of eigenlines induced by the monomial matrix representing \(v\), hence simply transitively, so \(Z\simeq\operatorname{Spec}L\). Under this splitting \(T_L\) is the diagonal torus modulo scalars. It fixes each eigenline, so the action of \(T\) on \(Z\simeq\operatorname{Spec}L\) is trivial over \(F\).

\emph{General \(\varphi\).}
Let \(F\) now be an arbitrary field, possibly imperfect, and let \(A\)
be a central simple \(F\)-algebra of degree \(n\ge3\). Assume that
\(L=F[\varphi]\subset A\) is \'etale of degree \(n\), or equivalently
that the reduced characteristic polynomial of \(\varphi\) is separable.
Left multiplication by \(\varphi\) defines a section of
\(\EE^\vee=\mathcal{T}_{\mathrm{SB}(A)}\) as above.

Let \(F_s\) be a separable closure of \(F\). Then \(A_{F_s}\) is split
and \(L\otimes_F F_s\simeq\prod_{\tau:L\to F_s}F_s\), where the product
runs over \(F\)-algebra maps. In the standard \(n\)-dimensional module
of \(A_{F_s}\), the \(n\) primitive idempotents of this product have
nonzero images whose direct sum is the whole module. These images are
therefore lines, with distinct eigenvalues \(\tau(\varphi)\).
At the line indexed by \(\tau\), the linearization of the vector field
has eigenvalues \(\tau'(\varphi)-\tau(\varphi)\) for \(\tau'\ne\tau\).
Thus the section is transverse and \(Z_{F_s}\) consists of \(n\)
reduced points.

The identification descends canonically. On \(Z\), left multiplication
preserves the universal ideal and induces
\[
 L\otimes_F\OO_Z\longrightarrow
 \operatorname{End}_{A_Z}(\mathcal I|_Z)=\OO_Z .
\]
The resulting morphism \(Z\to\operatorname{Spec}L\) sends the point
indexed by \(\tau\) to \(\tau\) after extension to \(F_s\). It is
therefore an isomorphism by faithfully flat descent. This argument
uses only the separability of \(L/F\) and the existence of a separable
splitting field for \(A\) \cite[Tags~074X and~03QR]{Stacks}.
In particular, it applies even when \(\operatorname{char}F\) divides
\(n\). The degree condition alone would allow a purely inseparable
field \(L\), in which case the distinct-eigenvalue argument fails.

The associated hyperplane section is
\[
 Y_A=\{(I_1\subset I_{n-1})\in X\mid \varphi I_1\subset I_{n-1}\}.
\]
The torus \(T=(\operatorname{Res}_{L/F}\mathbb G_m)/\mathbb G_m\)
fixes the section and acts trivially on \(Z\). As above, its rational
cocharacter space is the permutation representation on the embeddings
of \(L\) modulo the diagonal. Thus \(T\) is anisotropic precisely when
\(L\) is a field.

\emph{The split equivariant case.} There is also a split \(T\)-equivariant version. Let \(B=\PP^{n-1}\) with the action of the diagonal torus \(T\) modulo scalars. Choose the lift to \(\mathrm{GL}_n\) with last diagonal entry \(1\) to linearize \(\OO(1)\). Let \(\EE=\Omega_{\PP^{n-1}}\) with its natural \(T\)-linearization, and let \(s\) be the vector field induced by a diagonal matrix with pairwise distinct entries. Since this matrix commutes with \(T\), the section \(s\) is \(T\)-invariant. Then \(X\) is the Milnor hypersurface \(\{V_1\subset V_{n-1}\subset F^n\}\), and \(Z\) is the set of the \(n\) \(T\)-fixed points of \(\PP^{n-1}\).
\end{ex}

\begin{rem}\label{rem:milnor-graph}
The hyperplane section \(Y\) of Example~\ref{ex:milnor} is a pullback of
the incidence correspondence of Example~\ref{ex:twisted-incidence}.
For \(A=D\) and \(n=p\) this is the correspondence as stated there;
the same construction applies to \(S=\mathrm{SB}(A)\) in any degree
\(n\ge3\). Write \(C\to S\times S\) for the projection sending a triple
\((I_1,I_2,H)\), with \(I_1,I_2\subset H\) and \(H\) of reduced
dimension \(n-1\), to \((I_1,I_2)\). Since \(u\in A^\times\), left
multiplication defines an automorphism of \(S\). Its graph, with the
factors in the indicated order, gives
\[
\gamma_u\colon S\longrightarrow S\times S,\qquad I\longmapsto(uI,I).
\]
Over \(F\) we have \(\gamma_u^*C\simeq Y\): a point of the pullback
is a flag \(I\subset H\) with \(uI\subset H\). Indeed, the universal
map \(I_1\to A/I_2\) pulls back to \(uI\to A/I\). Under the
identification \(I\xrightarrow{\ u\cdot\ }uI\), this is the defining
section \(x\mapsto ux\bmod I\) of Example~\ref{ex:milnor}.

In particular, \(\gamma_u^{-1}(\Delta_S)\) is the fixed-point scheme
of \(u\) on \(S\), hence is \(\operatorname{Spec}L\) for \(L=F[u]\).
Over a splitting field its points are the \(n\) eigenlines of \(u\),
each reduced since the eigenvalues are distinct. The torus
\(T=(\operatorname{Res}_{L/F}\mathbb G_m)/\mathbb G_m\) commutes with
\(u\), so \(\gamma_u\) and the pullback identification are \(T\)-equivariant
for the diagonal action on \(S\times S\).
\end{rem}

\begin{ex}[The Cayley Grassmannian]\label{ex:cayley}
Let \(\mathbb O\) be an octonion algebra over a field \(F\) of characteristic
zero, and let \(G=\operatorname{Aut}(\mathbb O)\). If \(\mathbb O\) is a
division algebra, then \(G\) is anisotropic of type \(G_2\). On the
seven-dimensional trace-zero subspace \(V\subset\mathbb O\), multiplication
and the polar form of the norm define the \(G\)-invariant alternating form
\[
\varphi(x,y,z)=\langle xy,z\rangle.
\]
Let \(B=\operatorname{Gr}(4,V)\), with tautological subbundle \(\mathcal U\),
and take \(\EE=\bigwedge^3\mathcal U\). Restriction of \(\varphi\) to a
four-plane \(W\) defines an invariant section \(s(W)=\varphi|_W\) of
\(\EE^\vee\). Its zero scheme is the Cayley Grassmannian
\[
Z=\operatorname{CG}(\mathbb O)
  =\{W\in B\mid \varphi|_W=0\}.
\]
In the split model this is Manivel's smooth eightfold of four-dimensional
unital octonion subalgebras: a subalgebra \(A\) corresponds to its
orthogonal complement \(W=A^\perp\subset V\) \cite[Prop.~3.2 and Cor.~3.3]{Man18}.
The identification is equivariant for the automorphism group of the split
algebra and hence descends to \(F\). In particular, \(Z\) is smooth of
codimension four in \(B\). This equals the rank of \(\EE^\vee\), so \(s\)
is transverse.

Since every nonzero trivector in a four-plane is decomposable, a line
in \(\bigwedge^3 W\) has the form \(\bigwedge^3 L\) for a unique
three-plane \(L\subset W\). Thus \(X=\PP(\EE)\) identifies with
\(\operatorname{Fl}(3,4;V)\), and its hyperplane section is
\[
Y=\{(L\subset W)\in\operatorname{Fl}(3,4;V)\mid\varphi|_L=0\}.
\]
The fibre over \(W\) is a hyperplane \(\PP^2\) in
\(\operatorname{Gr}(3,W)\) if \(\varphi|_W\ne0\), and the whole
\(\operatorname{Gr}(3,W)\simeq\PP^3\) if \(W\in Z\).
Example~\ref{ex:cayley-dec} uses both projections from this flag variety
to compute \(M_G(Y)\).
\end{ex}

\begin{ex}[The reduced trace for an orthogonal involution]\label{ex:spin-trace}
Let \(A\) be a central simple algebra of even degree \(n\ge8\) over a field
\(F\) of characteristic zero, with orthogonal involution \(\sigma\).
Let \(G=\operatorname{Spin}(A,\sigma)\) act on \(B=\mathrm{SB}_2(A)\),
the variety of right ideals of reduced dimension two, through its adjoint
group. Write \(\mathcal I\subset A_B\) for the tautological right ideal.
Inside the constant bundle \(A_B\) take
\[
\EE=\mathcal I\cap\operatorname{Sym}(A_B,\sigma),\qquad
s=\operatorname{Trd}_A|_{\EE}\colon\EE\longrightarrow\OO_B .
\]
Conjugation preserves the involution and the reduced trace, so \(s\) is
\(G\)-invariant. Both the intersection and the map are defined over \(F\).

Over a splitting field write
\((A,\sigma)=(\operatorname{End}(V),\operatorname{ad}_b)\) for a
nondegenerate symmetric bilinear form \(b\). At a two-plane \(U\subset V\),
the ideal consists of endomorphisms with image in \(U\). Identifying
\(V^\vee\) with \(V\) via \(b\), this ideal is \(U\otimes V\), and
\(\sigma\) interchanges the tensor factors. Hence its symmetric part
is \(\operatorname{Sym}^2U\), and \(\EE\) is a rank-three subbundle.
The tensor \(u\otimes u\) acts by \(v\mapsto b(u,v)u\), with trace
\(b(u,u)\). Thus \(s_U\) is the restriction of the quadratic form to \(U\).
Its zero scheme descends to the variety of isotropic right ideals
\[
Z=\{I\in\mathrm{SB}_2(A)\mid \sigma(I)I=0\}
\]
(cf.\ \cite{KMRT98}). At an isotropic \(U\), the differential takes
\(f\in\operatorname{Hom}(U,V/U)\) to the symmetric form
\((u,v)\mapsto b(f(u),v)+b(u,f(v))\). It is surjective since
\(V/U\to U^\vee\) is surjective and \(2\) is invertible.
This proves transversality over \(F\).

The plane \(\PP(\operatorname{Sym}^2U)\) is the span of the Veronese
conic \(v_2(\PP(U))\). The trace hyperplane contains this plane precisely
when \(\PP(U)\) is a line on the quadric of \(b\). Over \(F\) the associated
hypersurface \(Y\) parametrizes pairs \((I,[a])\) with
\(a\in\EE_I\) and \(\operatorname{Trd}_A(a)=0\). If \(A\) is a division
algebra of degree eight, then \(\sigma(a)a\ne0\) for every nonzero \(a\);
the involution and its spin group are anisotropic. In this case \(Z\) is
the twisted \(D_4/P_2\), the variety of parabolic subgroups of \(G\) of
type \(2\). Its motive occurs in Example~\ref{ex:planes-dec}.
\end{ex}

\begin{ex}[Planes on the Cayley plane]\label{ex:albert}
Let \(J\) be an Albert algebra over a field \(F\) of characteristic zero and
let \(G=\operatorname{Aut}(J)\), a group of type \(F_4\). The quadratic
adjoint \(x\mapsto x^\#\) defines the Cayley plane
\(C=\{[x]\in\PP(J)\mid x^\#=0\}\). The Jordan trace cuts out the
\(G\)-invariant hyperplane section \(H=C\cap\PP(\ker\operatorname{Tr})\).
Over a splitting field, \(C\) is \(E_6/P_1\) and \(H\) is the smooth
homogeneous variety \(F_4/P_4\) \cite{PTF11}. By equivariance, \(H\) is
the variety of parabolic subgroups of \(G\) of type~\(4\) over \(F\).

Write \(F_2(C)\) for the Fano scheme of projective planes contained in \(C\).
Take \(B=F_2(C)\) and let \(\EE=\mathcal U\subset J\otimes_F\OO_B\) be the
tautological bundle of rank three. Geometrically \(B\) is \(E_6/P_4\),
and \(\PP_B(\mathcal U)\to C\) is the homogeneous projection from the
point--plane flag variety \cite[Thm.~4.9]{LaMa03}. In Bourbaki
numbering the chain of type \(A_2\) starting at node \(1\) is
\(1,3\), with boundary node \(4\).

We justify the scheme structure here and for the Freudenthal variety
below. Work over an algebraically closed field of characteristic zero
and let \(D_0\) denote either split homogeneous variety. The scheme of
lines on \(D_0\) is smooth. Indeed, the normal bundle of a line is a
quotient of the globally generated tangent bundle restricted to that
line, hence has vanishing \(H^1\). The incidence of pointed lines is
therefore smooth. Evaluation at the marked point is smooth by generic
smoothness and transitivity. Thus the scheme of directions of lines
through a fixed point is smooth and, by \cite[\S4]{LaMa03}, homogeneous
under a Levi subgroup of the point stabilizer. Planes through the
point correspond scheme-theoretically to lines in this scheme of
directions. Indeed, in affine coordinates centred at the point, requiring
each homogeneous part of every defining polynomial to vanish
on a two-dimensional space of directions is precisely the condition
that the corresponding plane lie in \(D_0\), also over a test ring.
The same normal bundle argument now proves smoothness of the scheme
of planes through the point. The pointed-plane incidence becomes a
product over \(D_0\) after pullback along the orbit map, so it is smooth.
Its projection to the plane scheme is a projective bundle, proving
smoothness of the latter.

Restricting the trace to \(U\)
defines a \(G\)-invariant section \(s(U)=\operatorname{Tr}|_U\) of
\(\mathcal U^\vee\). Its zero scheme is \(Z=F_2(H)\), since the trace
vanishes on \(U\) precisely when \(\PP(U)\subset H\). The associated
hyperplane section is the incidence variety
\[
Y=\{(\Pi,x)\mid \Pi\in F_2(C),\ x\in\Pi\cap H\}.
\]
The fibre over \(\Pi\) is a line for \(\Pi\not\subset H\), and is the
whole plane for \(\Pi\subset H\).

To check transversality, use the other projection. The map
\(\PP_B(\mathcal U)\to C\) is smooth after passage to a splitting field,
hence smooth over \(F\). Its pullback \(Y\to H\) is smooth, so \(Y\)
is smooth over \(F\). At a geometric zero \(b\) of \(s\), if
\(ds_b\colon T_bB\to\mathcal U_b^\vee\) were not surjective, some
\(0\ne u\in\mathcal U_b\) would annihilate its image. The differential
of the local equation \(s(b')(u')=0\) would then vanish at \((b,[u])\):
its base derivative is \(ds_b(-)(u)\) and its fibre derivative vanishes
since \(s(b)=0\). This contradicts smoothness of the hypersurface \(Y\).
Thus \(Z\) is smooth of codimension three in \(B\).

For an anisotropic example take \(F=\mathbb R\) and the Euclidean Albert
algebra \(J=\operatorname{Herm}_3(\mathbb O_{\mathrm{div}})\) of Hermitian
matrices over the real division octonions. Then \(G\) is the compact real
form of \(F_4\). A real point of \(H\) would be represented by a nonzero
trace-zero element \(x\) of rank one, so \(x^2=(\operatorname{Tr}x)x=0\).
This contradicts positive definiteness of \(x\mapsto\operatorname{Tr}(x^2)\).
Consequently \(F_2(H)\) has no real points. It is geometrically nonempty:
the split Cayley plane contains linear \(\PP^3\)'s \cite[\S4]{LaMa03},
each of which meets the trace hyperplane in at least a plane.
See Example~\ref{ex:planes-dec} for the decomposition.
\end{ex}

\begin{ex}[Planes on the Freudenthal variety]\label{ex:freudenthal}
Let \(J\) be an Albert algebra over a field \(F\) of characteristic zero,
with cubic norm \(N\). Its group of linear norm isometries
\(G=\operatorname{Isom}(J,N)\) is simply connected of type \(E_6\)
\cite{GPR23}. If \(J\) is a division algebra, then \(G\) is anisotropic.
Indeed, a nontrivial split torus in \(G\) would have a nonzero weight
\(\chi\) on \(J\). For an \(F\)-rational vector \(x\ne0\) of weight \(\chi\),
invariance and homogeneity give \(N(x)=\chi(t)^3N(x)\) for all \(t\)
in the torus, forcing \(N(x)=0\).

Put \(V=F\oplus J\oplus J^\vee\oplus F\), with coordinates
\((\alpha,x,\xi,\beta)\). Let \(D\subset\PP(V)\) be the closure of
\[
x\longmapsto [1:x:dN_x:N(x)] .
\]
After base change to a splitting field this is the Freudenthal variety
\(E_7/P_7\) in its minimal embedding \cite{LaMa01}. The group \(G\) acts
naturally on \(J\), dually on \(J^\vee\), and trivially on the two scalar
summands. It therefore preserves \(D\) and the linear form
\(\ell=\alpha-\beta\). The hyperplane section \(H=D\cap\PP(\ker\ell)\)
compactifies the affine norm-one variety \(N(x)=1\).
To see that \(H\) is smooth also along the boundary, pass to a splitting
field. Under the invariant symplectic identification \(V^\vee\simeq V\),
the projective dual of \(D\) is the Freudenthal quartic. Its restriction
to the two scalar summands is a nonzero multiple of \((\alpha\beta)^2\)
\cite[\S\S5.2--5.3]{LaMa01}. The two trivial \(E_6\)-summands pair perfectly with each other by
invariance and nondegeneracy, since the other two summands have no
invariants. The vector corresponding to \(\ell\) has both scalar
coordinates nonzero, so the hyperplane is transverse to \(D\).

Let \(B=F_2(D)\) parametrize projective planes on \(D\), and take
\(\EE=\mathcal U\), the tautological rank-three bundle on \(B\).
Restriction of \(\ell\) defines a \(G\)-invariant section of
\(\mathcal U^\vee\) whose zero scheme is \(Z=F_2(H)\).
The associated hyperplane section is
\[
Y=\{(\Pi,x)\mid \Pi\in F_2(D),\ x\in\Pi\cap H\}.
\]
Over a splitting field the universal point--plane incidence
\(\PP_B(\mathcal U)\to D\) is a homogeneous flag projection.
Indeed, the chain \(7,6\) has boundary node \(5\), so geometrically
\(B=E_7/P_5\) by \cite[Thm.~4.9]{LaMa03} and the scheme argument
of Example~\ref{ex:albert}. Its pullback \(Y\to H\) is smooth, so \(Y\) is smooth
over \(F\). The differential argument of Example~\ref{ex:albert} now shows
that the section on \(B\) is transverse. The fibre of \(Y\to B\) is a line
off \(F_2(H)\) and the whole plane on \(F_2(H)\). See
Example~\ref{ex:planes-dec} for the motivic decomposition.
\end{ex}

\begin{ex}[The infinitesimal action in types \(E_7\) and \(E_8\)]\label{ex:exceptional-action}
Let \(G\) be a simple group of type \(E_7\) or \(E_8\) over a field \(F\)
of characteristic zero, and set \(\mathfrak g=\operatorname{Lie}(G)\).
In type \(E_7\) take \(D=\operatorname{Par}_7(G)\), geometrically the
\(27\)-dimensional Freudenthal variety \(E_7/P_7\) \cite{LaMa01}.
In type \(E_8\) take \(D=\operatorname{Par}_8(G)\) in Bourbaki numbering.
Its adjoint embedding \(D\subset\PP(\mathfrak g)\) identifies it over
a splitting field with the projectivization of the minimal nonzero
nilpotent orbit. In this case \(\dim D=57\): the Levi root system of
\(P_8\) is \(E_7\), so \(120-63=57\) positive roots lie outside the Levi.
In either type the compact real form gives an anisotropic example;
\(D(\mathbb R)=\varnothing\) since a real point would define a proper
real parabolic subgroup.

Put \(d=\dim D\) and let \(G\) act diagonally on
\(B=D\times\PP(\mathfrak g)\), with the adjoint action on the second factor.
At a geometric point \(P\in D\), the infinitesimal action is the quotient
\(\mathfrak g\to T_PD=\mathfrak g/\operatorname{Lie}(P)\).
It gives a surjection \(\mathfrak g\otimes\OO_D\to T_D\) over \(F\);
write \(\mathcal P\) for its kernel. Restricting its pullback to the
tautological line on the second factor defines a \(G\)-invariant section of
\[
\EE^\vee=\operatorname{pr}_1^*T_D\otimes
              \operatorname{pr}_2^*\OO_{\PP(\mathfrak g)}(1).
\]
Its zero scheme is the projective subbundle \(Z=\PP_D(\mathcal P)\)
of pairs \((P,[a])\) such that \(a\in\operatorname{Lie}(P)\).
Thus \(Z\) is smooth of codimension \(d=\operatorname{rk}\EE^\vee\),
and the section is transverse. In type \(E_8\) the adjoint embedding
makes this condition explicit: at a point \([x]\in D\) the infinitesimal
action of \(a\) on the line \(Fx\) sends \(x\) to \([a,x]\bmod Fx\).
Thus \(Z\) is given by the condition \([a,x]\in Fx\) on geometric lines
(with scalars extended to their field of definition).

The associated hyperplane section \(Y\) consists of triples
\((P,[a],[\lambda])\), with \([\lambda]\in\PP(T_P^*D)\), satisfying
\[
\lambda\bigl(a\bmod\operatorname{Lie}(P)\bigr)=0.
\]
Its fibre over \(B\) is \(\PP^{d-2}\) off \(Z\) and \(\PP^{d-1}\)
over \(Z\). See Example~\ref{ex:exceptional-action-dec} for the decomposition.
\end{ex}

\section{Equivariant oriented cohomology}\label{sec:prelim}

In this section we recall the Borel construction of equivariant oriented
cohomology \(\hG^*\) as an inverse limit over mixed quotients
\cite[\S\S3, 5]{HML13}. We establish only the properties used later: pull-backs
and push-forwards, Chern classes, the projective bundle theorem and the
self-intersection formula. All groups are graded by codimension.

Let \(G\) be a linear algebraic group over \(F\). We denote by \(\Gvar\) the
category of smooth quasi-projective \(G\)-varieties over \(F\) admitting a
\(G\)-linearized ample line bundle, with \(G\)-equivariant morphisms, and we
write \(\mathrm{pt}=\operatorname{Spec}F\).

Let \(\mathrm{h}^*\) be an oriented cohomology theory on smooth
quasi-projective varieties over \(F\) in the sense of \cite[Def.~1.1.2]{LM07}. Thus we use a
contravariant functor to commutative graded rings with push-forwards
\(f_*\colon\mathrm h^q(Y)\to\mathrm h^{q+\dim X-\dim Y}(X)\) along projective
morphisms, satisfying transverse base change, the projection formula,
extended homotopy invariance (including torsors under vector bundles)
and the projective bundle formula. We use the associated Chern classes
with \(c_1(L)=0_L^*(0_L)_*1\) for a line bundle \(L\). Products
commute without signs in the codimension grading. We assume in addition the following localization property.
\begin{itemize}
\item[\textup{(Loc)}] For every closed immersion \(Z\hookrightarrow X\) of
smooth varieties of pure codimension \(c\) with open complement \(U\), the
sequence
\(\mathrm h^{q-c}(Z)\to\mathrm h^{q}(X)\to\mathrm h^{q}(U)\to0\) is exact.
\end{itemize}
It holds, for example, for Chow groups, for \(K_0[\beta,\beta^{-1}]\) and, if
\(\operatorname{char}F=0\), for algebraic cobordism \(\Omega^*\)
\cite[Thm.~3.2.7]{LM07} and for the free theories
\(\Omega^*\otimes_{\mathbb L}R\) for a graded coefficient algebra
\(R\), by right exactness of tensor product. We require \textup{(Loc)}
only for the ordinary theory.

Fix a good system \((V_m,P_m)_{m\ge0}\) for \(G\): each \(V_m\) is a finite
dimensional representation of \(G\), \(P_m\subset V_m\) is a \(G\)-invariant
open subset on which \(G\) acts freely with principal quotient
\(P_m\to P_m/G\) and quasi-projective base, \(V_{m+1}=V_m\oplus E_m\) with \(P_m\times E_m\subset
P_{m+1}\), and \(\operatorname{codim}(V_m\setminus P_m,V_m)\to\infty\). For
\(G=\{1\}\) we take \(P_m=V_m=\{0\}\). For \(X\in\Gvar\) the mixed quotient
\(X_m=(X\times P_m)/G\) is smooth and quasi-projective.
Indeed, an equivariant locally closed embedding of \(X\) into the
projective space of a representation descends to a locally closed
embedding into a projective bundle over \(P_m/G\). Such an embedding
is obtained from a sufficiently high power of the linearized ample
bundle by taking a finite-dimensional \(G\)-stable space of sections
containing sections giving an immersion. Smoothness follows by descent
along the smooth surjection \(X\times P_m\to X_m\).
The variety \((X\times P_m\times E_m)/G\) is a vector bundle over \(X_m\) and
an open subvariety of \(X_{m+1}\). Restriction to this open followed by
pull-back along its zero section gives transition maps
\(\mathrm h^q(X_{m+1})\to\mathrm h^q(X_m)\), and we set
\[
 \hG^q(X)=\varprojlim_m\mathrm h^q(X_m),\qquad \hG^*(X)=\bigoplus_q\hG^q(X).
\]
For \(G=\{1\}\) this gives \(\mathrm h^*(X)\). We use one fixed good system
throughout the paper. For instance, embed \(G\) into \(\mathrm{GL}_d\)
and take the opens of full-rank \(d\times(d+m)\) matrices, with the
action by left multiplication. Their complements have codimension
\(m+1\). The quotient by \(\mathrm{GL}_d\) is a Grassmannian and the
quotient by \(G\) is the associated bundle with fibre
\(G\backslash\mathrm{GL}_d\), which admits an equivariant locally closed
immersion into a projective representation space by the stabilizer-of-a-line
theorem \cite[Thm.~4.27]{Mi17}. This also gives quasi-projectivity. We use the principal bundles
in the faithfully flat topology, so the construction includes nonsplit
reductive groups.

\begin{prop}\label{prop:operations}
Let \(f\colon Y\to X\) be a morphism in \(\Gvar\), with \(X,Y\) of pure
dimension, and put \(e=\dim X-\dim Y\). There are pull-backs
\(f^*\colon\hG^q(X)\to\hG^q(Y)\) and, if \(f\) is projective, push-forwards
\(f_*\colon\hG^q(Y)\to\hG^{q+e}(X)\). The groups \(\hG^*(X)\) form a commutative
graded ring, and these operations satisfy functoriality, transverse base
change and the projection formula.
\end{prop}
\begin{proof}
If \(f\) is projective, the induced \(f_m\colon Y_m\to X_m\)
is proper by descent. A linearized ample bundle on \(Y\) is
\(f\)-ample and descends to an \(f_m\)-ample bundle, since relative
ampleness can be checked after faithfully flat quasi-compact base change
\cite[Tag~0D2P]{Stacks}. Thus \(f_m\)
is projective. Moreover, \(\dim X_m-\dim Y_m=e\). They are compatible with the open immersions and
zero sections defining the transitions, and the corresponding squares are
Cartesian and transverse, since over the principal bundles they are products
of \(f\) with the inclusions of the approximation spaces. Hence functoriality
of pull-backs and transverse base change make \(f_m^*\) and \((f_m)_*\)
compatible with the transitions. A transverse square in \(\Gvar\) stays
transverse on mixed quotients, as can be checked after the smooth surjective
pull-back along \(X\times P_m\to X_m\). Products, units and the projection
formula hold at each stage and are compatible with pull-backs, so all
assertions follow degreewise in the limit.
\end{proof}

For a \(G\)-equivariant vector bundle \(E\) on \(X\in\Gvar\), the descent
\(E_m=(E\times P_m)/G\) is a vector bundle on \(X_m\), and we set
\(c_a^G(E)=(c_a(E_m))_m\in\hG^a(X)\).

\begin{prop}\label{prop:chern}
The classes \(c_a^G(E)\) are natural for pull-backs and satisfy the Whitney
sum formula. If an equivariant section of a rank-\(r\) bundle \(E\) on
\(X\in\Gvar\) has smooth zero scheme \(i\colon Z\hookrightarrow X\) of
codimension \(r\), then \(i_*1_Z=c_r^G(E)\) in \(\hG^r(X)\).
\end{prop}
\begin{proof}
Naturality of ordinary Chern classes for pull-backs gives compatibility with
the transitions and naturality in the limit; the Whitney formula holds at
each stage. We spell out the Euler class argument for the last assertion.
For an ordinary bundle \(V\) with zero section \(z\), put \(e(V)=z^*z_*1\).
Transverse base change for the zero section shows that \(e\) commutes
with arbitrary pullback of bundles on smooth bases. For a sum of lines
\(V=\bigoplus_i L_i\), the coordinate zero divisors in its total space
meet transversely in \(z\). Their classes are the pullbacks of
\(c_1(L_i)\) by the normalization and homotopy invariance. Hence
\(e(V)=\prod_i c_1(L_i)\). In general pull back first to the full
flag bundle of \(V\), then to the successive torsors of splittings of
the tautological filtration. These pullbacks are injective by the
projective bundle formula and extended homotopy invariance, respectively.
The split calculation and Whitney's formula give
\(e(V)=c_{\operatorname{rk}V}(V)\) on the original base.

Now the section descends to a section of
\(E_m\) with zero scheme \(Z_m\), which is smooth of codimension \(r\) by a
check after pull-back to \(X\times P_m\). The section \(s_m\) and the zero section \(s_0\) induce the same
pullback, since both invert pullback by the bundle projection.
Transverse base change therefore gives
\((i_m)_*1_{Z_m}=s_m^*(s_0)_*1_{X_m}=c_r(E_m)\), where \(s_0\) is the zero
section. Take the limit.
\end{proof}

\begin{prop}\label{prop:pbt}
Let \(E\) be a \(G\)-equivariant vector bundle of rank \(r+1\) on
\(X\in\Gvar\), let \(p\colon\PP(E)\to X\) be its projective bundle and
\(\xi=c_1^G(\OO(1))\). Then
\[
 \bigoplus_{a=0}^r\hG^{q-a}(X)\xrightarrow{\ \sim\ }\hG^q(\PP(E)),
 \qquad(u_a)\longmapsto\sum_{a=0}^r\xi^a\,p^*u_a .
\]
\end{prop}
\begin{proof}
We have \(\PP(E)_m=\PP(E_m)\), with \(\OO(1)\) descending to \(\OO(1)\). The
ordinary projective bundle isomorphisms commute with the transitions by
naturality of pull-backs and of \(c_1\), and finite direct sums commute with
inverse limits.
\end{proof}

\begin{lem}[Self-intersection formula]\label{lem:selfint}
Let \(\iota\colon Z\hookrightarrow X\) be a closed immersion of codimension
\(r\) in \(\Gvar\). For every \(\alpha\in\hG^q(Z)\) one has
\[
 \iota^*\iota_*(\alpha)=c_r^G(N_{Z/X})\cdot\alpha
 \quad\text{in }\hG^{q+r}(Z).
\]
\end{lem}
\begin{proof}
Write \(\alpha=(\alpha_m)_m\) with \(\alpha_m\in\mathrm h^q(Z_m)\). The
immersion \(\iota_m\colon Z_m\hookrightarrow X_m\) is regular with normal
bundle \((N_{Z/X}\times P_m)/G\) by smooth descent. We give the ordinary argument
explicitly (compare the excess formula in \cite[Prop.~7.1]{Vi19}).
Suppress \(m\) and form the deformation to the normal bundle
\[
 D=\operatorname{Bl}_{Z\times\{0\}}(X\times\mathbb A^1)
       \setminus\widetilde{X\times\{0\}} .
\]
The tilde denotes strict transform. The strict transform of
\(Z\times\mathbb A^1\) gives a closed immersion
\(k\colon Z\times\mathbb A^1\hookrightarrow D\) specializing from
\(\iota\) at \(1\) to the zero section \(z\) of \(N_{Z/X}\) at \(0\).
Both spaces are smooth over \(\mathbb A^1\). Indeed, in local
\'etale coordinates in which \(Z\) is cut out by \(y_1,\ldots,y_r\),
the deformation chart has equations \(y_i=t v_i\), and \(k\) is
given by \(v_i=0\). In particular the fibre squares are transverse.

For \(p\colon Z\times\mathbb A^1\to Z\), the class
\(k^*k_*p^*\alpha\) has equal restrictions at \(1\) and \(0\) by
homotopy invariance. Transverse base change identifies these restrictions
with \(\iota^*\iota_*\alpha\) and \(z^*z_*\alpha\), respectively.
Writing \(\alpha=z^*\pi_N^*\alpha\) for the bundle projection \(\pi_N\),
the projection formula gives
\(z^*z_*\alpha=e(N_{Z/X})\alpha=c_r(N_{Z/X})\alpha\)
by the preceding Euler class calculation. Applying this identity at each
stage proves the lemma.
\end{proof}

\section{The hyperplane sections of projective bundles}\label{sec:hyperplane}
In this section we compute the equivariant oriented cohomology of the hyperplane section \(Y\). The main result, Theorem~\ref{prop:equivariant-chow-computations}, decomposes \(\hG^*(Y)\) into \(r\) shifted copies of \(\hG^*(B)\) and one shifted copy of \(\hG^*(Z)\). Uniqueness of this decomposition rests on Lemma~\ref{lem:inj}, which gives a left inverse of \(j_*\circ g^*\) via the self-intersection formula.

Write \(X_U=X\times_B U\). In the following diagram \(i'\) is
the composite \(Y_U\hookrightarrow X_U\hookrightarrow X\).
\[
\begin{tikzcd}[cramped]
	{Y_Z=\PP(\EE|_Z)} && {X=\PP(\EE)} && {X_U=\PP(\EE|_U)} \\
	\\
	&& Y && {Y_U=\PP(\FF|_U)}
  \arrow["{j'}", hook, from=1-1, to=1-3]
	\arrow["{j}"', hook, from=1-1, to=3-3]
	\arrow[hook', from=1-5, to=1-3]
	\arrow["i", hook', from=3-3, to=1-3]
	\arrow["{i'}"', hook', from=3-5, to=1-3]
	\arrow[hook', from=3-5, to=1-5]
	\arrow[hook', from=3-5, to=3-3]
\end{tikzcd}
\]

Observe that
by the equivariant projective bundle theorem, the ring \(\hG(X)\) is a free \(\hG(B)\)-module with basis
\[
1, H_X, H_X^2, \dots, H_X^r,
\quad \text{where } H_X = c_1^G\bigl(\OO_X(1)\bigr).
\]
Similarly \(\hG(Y_Z)\) as a module over \(\hG(Z)\), with basis
\[
1, x_Z, x_Z^2, \dots, x_Z^r,
\quad \text{where } x=i^*H_X,\qquad x_Z=j^*x=j'^*H_X.
\]

For \(r\ge1\) we claim that \(\hG(Y_U)\) is a free \(\hG(U)\)-module with basis
\[
1, x_U, x_U^2, \dots, x_U^{r-1},
\quad \text{where } x_U=x|_{Y_U}=i'^*H_X.
\]

Indeed, consider the inclusion
\[
Y_U=\PP(\FF|_U) \hookrightarrow X_U = \PP(\EE|_U)
\]
induced by \(\FF|_U \subseteq \EE|_U\). The tautological line bundle \(\OO_{\PP(\FF|_U)}(1)\) is the pullback of \(\OO_{\PP(\EE|_U)}(1)\). Since
\[
\OO_{\PP(\EE|_U)}(1) = \OO_{\PP(\EE)}(1)\big|_{X_U},
\]
it follows that
\[
c_1^G(\OO(1)_{\Pn(\cg{F}|_U)}) = i'^*(H_X).
\] 

\begin{rem}
By Proposition~\ref{prop:chern}, with brackets denoting pushforward of
the unit, we have
\[
[Y] = c_1^G\bigl(\OO_X(1)\bigr) = H_X \in \hG(X).
\]
In particular, the class of \(Y\) is the equivariant universal hyperplane class.

Likewise, after passage to the mixed quotients, transversality and the top Chern class formula for a zero scheme give
\[
[Z] = c_{r+1}^G(\EE^\vee) \in \hG(B).
\]
\end{rem}

\begin{rem}\label{rem:invariant}
The \(G\)-invariance of \(s\) is essential: it guarantees that \(Y\) is the divisor of a \(G\)-invariant section of \(\OO_X(1)\), so that \(\OO_X(Y)\simeq\OO_X(1)\) and \(N_{Y/X}\simeq\OO_X(1)|_Y\) as \(G\)-equivariant line bundles. If \(s\) is a semi-invariant for an \(F\)-character \(\chi\colon G\to\mathbb G_m\), then \(s\) is a \(G\)-invariant section of \((\EE\otimes\chi)^\vee\). Replacing \(\EE\) by \(\EE\otimes\chi\) does not change \(X\) as a \(G\)-variety, but replaces \(\OO_X(1)\) by \(\OO_X(1)\otimes\chi^{-1}\); after this replacement \(s\) is \(G\)-invariant and all statements below apply. Without it, one has \([Y]=c_1^G(\OO_X(1)\otimes\chi^{-1})\), which can differ from \(H_X\).
\end{rem}

For \(r=0\) we have \(X=B\), \(Y=Y_Z=Z\) and \(j=g=\id_Z\) under these identifications. The decomposition is then the identity on the \(Z\)-summand. We assume \(r\ge1\) in the proof. The following observation is the key ingredient for the uniqueness statement of Theorem~\ref{prop:equivariant-chow-computations}.

\begin{lem}\label{lem:inj}
The homomorphism
\[
j_*\circ g^*\colon \hG(Z)\to\hG(Y)
\]
is injective. More precisely, let \(\vartheta\colon\hG(Y_Z)\to\hG(Z)\) denote the coefficient at \(x_Z^r\) with respect to the \(\hG(Z)\)-basis \(1,x_Z,\ldots,x_Z^r\) of \(\hG(Y_Z)\). Then
\[
(-1)^r\,\vartheta\circ j^*\circ j_*\circ g^*=\id_{\hG(Z)}.
\]
\end{lem}

\begin{proof}
Since \(Z\) is the zero locus of the regular \(G\)-equivariant section \(s\) of \(\EE^\vee\), we have \(N_{Z/B}=\EE^\vee|_Z\), and since \(\pi\) is flat, \(N_{Y_Z/X}=g^*(\EE^\vee|_Z)\). Moreover, \(N_{Y/X}=\OO_X(1)|_Y\). The closed embeddings \(Y_Z\subset Y\subset X\) give an exact sequence of \(G\)-equivariant bundles on \(Y_Z\)
\[
0\to N\to g^*(\EE^\vee|_Z)\to \OO_X(1)|_{Y_Z}\to 0,\qquad N:=N_{Y_Z/Y},
\]
where \(N\) has rank \(r\). Since \(c^G(\OO_X(1)|_{Y_Z})=1+x_Z t\), comparing coefficients in
\(c^G(N)\,(1+x_Z t)=g^*c^G(\EE^\vee|_Z)\) gives
\[
c_r^G(N)=\sum_{k=0}^{r}(-1)^k\,g^*\bigl(c_{r-k}^G(\EE^\vee|_Z)\bigr)\,x_Z^k .
\]
Let \(\beta\in\hG(Z)\). By the self-intersection formula of Lemma~\ref{lem:selfint} applied to the class \(g^*\beta\),
\[
j^*j_*\bigl(g^*\beta\bigr)=c_r^G(N)\,g^*\beta=\sum_{k=0}^{r}(-1)^k\,g^*\bigl(c_{r-k}^G(\EE^\vee|_Z)\,\beta\bigr)\,x_Z^k .
\]
This is already the expansion in the basis \(1,x_Z,\ldots,x_Z^r\), and its coefficient at \(x_Z^r\) equals \((-1)^r\beta\).
\end{proof}

\begin{rem}
The proof uses only the projective bundle theorem for \(Y_Z\to Z\), the Whitney formula and Lemma~\ref{lem:selfint}. In particular, it does not depend on the formal group law of \(\mathrm{h}\) or on the \(G\)-fixed points. For a general oriented theory, this coefficient map can differ from the projective bundle push-forward. For example, if \(g\colon\mathbb P^1\to\operatorname{Spec}F\) is the structure morphism, then \(\vartheta(1)=0\), whereas in algebraic cobordism \(g_*(1)=[\mathbb P^1]\neq 0\). For \(\mathrm{h}=\mathrm{CH}\) and \(G=\{1\}\) one has \(\vartheta=g_*\), and the lemma becomes the identity \(g_*\,j^*j_*\,g^*=(-1)^r\,\id\) from the proof of \cite[Thm.~3.1]{Ji23}.
\end{rem}

We now state the decomposition. If \(Z=\emptyset\), its summand
is understood to be zero.

\begin{thm}\label{prop:equivariant-chow-computations}
\textup{(i)} The homomorphism of abelian groups
\[
\varphi_G \colon \hG(X) \oplus \hG(Y_Z)
\to \hG(Y)\] defined by
\(\varphi_G(\alpha,\beta)=i^*(\alpha)+j_*(\beta)
\) is surjective.

\smallskip

\textup{(ii)} For every class \(\gamma\in \hG(Y)\), there exist
\[
\alpha_0,\ldots,\alpha_{r-1}\in \hG(B)
\quad\text{and}\quad
\beta\in \hG(Z)
\]
such that
\[
\varphi_G\!\left(
\sum_{a=0}^{r-1}\pi^*(\alpha_a)H_X^a,\,
g^*(\beta)
\right)=\gamma.
\]

\smallskip

\textup{(iii)} Moreover, the elements from \textup{(ii)} are unique.
\end{thm}

\begin{proof}
Take the good system \((V_m,P_m)\) over \(F\) fixed in Section~\ref{sec:prelim} and write \(W_m=(W\times P_m)/G\). Equivariant descent along the principal \(G\)-bundle gives a vector bundle \(\mathcal E_m\) on \(B_m\) and a section \(s_m\) of its dual. Projectivization and formation of the zero scheme commute with this descent, so \(X_m=\mathbb P(\mathcal E_m)\). Transversality can be checked after the smooth surjective pullback to \(B\times P_m\), so the resulting zero scheme and hyperplane section are \(Z_m\) and \(Y_m\). The base \(B_m\) is smooth and quasi-projective, and the projective bundles and closed embeddings in the diagram retain their projective pushforwards.

Set \(f=\pi\circ i\). In degree \(q\) consider
\[
\begin{aligned}
\Phi_m\colon\ \bigoplus_{k=0}^{r-1}\mathrm h^{q-k}(B_m)
 \oplus\mathrm h^{q-r}(Z_m)&\longrightarrow\mathrm h^q(Y_m),\\
((a_k),b)&\longmapsto
 \sum_{k=0}^{r-1}x_m^k f_m^*a_k+j_{m*}g_m^*b .
\end{aligned}
\]
We first prove that \(\Phi_m\) is an isomorphism. In this finite-stage calculation we suppress \(m\) on spaces, classes and maps, and all groups are ordinary \(\mathrm h\)-groups.

For surjectivity, expand the restriction of \(\gamma\in\mathrm h^q(Y)\) to \(Y_U\) in the projective bundle basis \(1,x_U,\ldots,x_U^{r-1}\), where \(U=B\setminus Z\). By \textup{(Loc)} for \(Z\subset B\), lift the coefficients to \(a_k\in\mathrm h^{q-k}(B)\). The difference \(\gamma-\sum_k x^k f^*a_k\) restricts to zero on \(Y_U\). By \textup{(Loc)} for \(Y_Z\subset Y\), it equals \(j_*\delta\) for some \(\delta\in\mathrm h^{q-r}(Y_Z)\). Write \(\delta=\sum_{\ell=0}^r x_Z^\ell g^*b_\ell\) in the projective bundle basis. For \(\ell\ge1\), divisor self-intersection for \(i\), the projection formula and flat base change along \(\pi\) give
\begin{equation}\label{eq:keyformula}
 j_*(x_Z^\ell g^*b_\ell)
 =i^*j'_*(x_Z^{\ell-1}g^*b_\ell)
 =x^{\ell-1} f^*(u_* b_\ell).
\end{equation}
Here \(j'=ij\), \(i^*i_*(v)=xv\), and \(j'_*g^*=\pi^*u_*\).
Thus each positive power contributes to one of the base summands, while the constant term contributes \(j_*g^*b_0\).

For uniqueness, suppose \(\gamma=\sum_k x^k f^*a_k+j_*g^*b\). Pushing forward to \(X\) gives
\[
 i_*\gamma=\sum_{k=0}^{r-1} H_X^{k+1}\pi^*a_k+\pi^*(u_*b).
\]
The coefficient at \(H_X^{k+1}\) is \(a_k\). Pulling back \(\gamma\) along \(j\) instead gives \(\sum_k x_Z^k g^*u^*a_k+j^*j_*g^*b\).
The sum has zero coefficient at \(x_Z^r\), so the ordinary case of Lemma~\ref{lem:inj} gives \(b=(-1)^r\vartheta(j^*\gamma)\). Its proof uses only the normal bundle sequence, self-intersection and the projective bundle formula, all of which apply over \(B_m\). This proves bijectivity at every stage.

To pass to the limit, observe that \(P_{m+1}\) contains the invariant open \(P_m\times E_m\). On mixed quotients the intermediate space \((W\times P_m\times E_m)/G\) is the vector bundle associated to \(W\times P_m\to W_m\) by the representation \(E_m\). The transition map is restriction to this open in the mixed quotient followed by the inverse of pullback along the associated vector bundle over \(W_m\). The tautological class pulls back to the tautological class under both maps. Pullback commutes with \(f^*\) and \(g^*\), and flat base change for the open immersion and vector bundle projection makes both pullbacks commute with \(j_*\). Hence the \(\Phi_m\) form an isomorphism of inverse systems. Taking the degreewise inverse limit commutes with the finite direct sum and gives the isomorphism with formula
\[
 ((a_k),b)\longmapsto\sum_{k=0}^{r-1}x^kf^*a_k+j_*g^*b
 \quad\text{in }\hG^q(Y).
\]
This proves \textup{(ii)} and \textup{(iii)}. Its image is contained in the image of \(\varphi_G\), which proves \textup{(i)}.
\end{proof}

\begin{rem}\label{rem:finite-stage-localization}
Ordinary localization \textup{(Loc)} on the mixed quotients does not
by itself give a localization sequence for the Borel theory \(\hG\):
inverse limits need not preserve right exactness. For equivariant Chow groups the relevant degrees stabilize
\cite{EG98}. For equivariant algebraic cobordism Krishna proves
surjectivity of restriction and obtains a short exact sequence when
there is an equivariant projective morphism from the ambient scheme
to the closed locus restricting to its identity
\cite[Prop.~5.3 and Cor.~6.2]{Kr12a}. Khan and Ravi explain the
problem with middle exactness in the proof of \cite[Thm.~20]{HML13}
and prove right-exact localization in characteristic zero for the
Heller--Malag\'on-L\'opez theory with rational coefficients
\cite[discussion of (0.5) and Cor.~8.15]{KR}. Their integral
result for equivariant motivic Borel--Moore homology with
\(\mathrm{MGL}\)-coefficients is a separate statement
\cite[Thm.~8.12]{KR}. We need no comparison of the two integral theories.

For this reason the proof of Theorem~\ref{prop:equivariant-chow-computations}
applies \textup{(Loc)} at each finite stage: first to \(Z_m\subset B_m\)
to lift coefficients from the open complement, and then to
\((Y_Z)_m\subset Y_m\) to express the remaining class as a pushforward.
The resulting decomposition maps \(\Phi_m\) are isomorphisms compatible
with the transition maps. Their degreewise inverse limit is therefore
an isomorphism. The same argument on products with a smooth projective
\(G\)-variety gives the motivic decomposition of
Corollary~\ref{cor:equivariant-psi-isomorphism}.
\end{rem}

\begin{rem}\label{rem:graded}
The maps \(i^*,\pi^*,g^*\) have degree \(0\), multiplication by \(H_X\) has degree \(1\), and \(j_*\) has degree \(r\) (the codimension of \(Y_Z\) in \(Y\)). If \(\gamma\) is homogeneous of degree \(n\), the construction in the proof of \textup{(ii)} produces homogeneous \(\alpha_a\) of degree \(n-a\) and \(\beta\) of degree \(n-r\). By uniqueness, Theorem~\ref{prop:equivariant-chow-computations} gives an isomorphism of graded groups
\[
\bigoplus_{a=0}^{r-1}\hG^{\,n-a}(B)\oplus\hG^{\,n-r}(Z)\xrightarrow{\ \sim\ }\hG^{\,n}(Y),
\]
\[
(\alpha_0,\ldots,\alpha_{r-1},\beta)\mapsto i^*\Bigl(\sum_{a=0}^{r-1}\pi^*(\alpha_a)H_X^a\Bigr)+j_*g^*(\beta).
\]
\end{rem}

\section{Equivariant motives}\label{sec:motives}

In this section we construct the category of \(G\)-equivariant \(\mathrm h\)-motives and prove the hyperplane decomposition formula, Corollary~\ref{cor:equivariant-psi-isomorphism}, by applying the computation of Section~\ref{sec:hyperplane} to the products \(S\times B\) and using a Manin-type identity principle. We then apply it to the examples of Section~\ref{sec:setup} and give a sufficient condition for strong Rost nilpotence of the resulting Chow motive.

In this section $S,T,W$ are smooth projective $G$-varieties of pure
dimension, with a $G$-linearized ample line bundle. All products are over
$F$ and carry the diagonal $G$-action. We use the Lefschetz twist convention
for motives. Write $d_S=\dim S$ and define correspondences of degree $e$ by
\[
 \operatorname{Corr}_{G,\mathrm{h}}^e(S,T)=\hG^{d_S+e}(S\times T).
\]
The choice of $d_S$ makes $e$ the degree of the induced operation:
a correspondence $\alpha$ sends $u\in \hG^j(S)$ to
$(p_T)_*(p_S^*u\cdot\alpha)\in \hG^{j+e}(T)$.

\begin{prop}
For $\alpha\in\operatorname{Corr}_{G,\mathrm{h}}^e(S,T)$ and
$\beta\in\operatorname{Corr}_{G,\mathrm{h}}^s(T,W)$ the formula
\[
 \beta\circ\alpha=(p_{13})_*
       (p_{12}^*\alpha\cdot p_{23}^*\beta)
 \in\operatorname{Corr}_{G,\mathrm{h}}^{e+s}(S,W)
\]
defines an associative composition. Here $p_{ab}$ are the projections
from $S\times T\times W$. The identity on $S$ is
$\delta_S=(\Delta_S)_*1_S$.
\end{prop}
\begin{proof}
The projection $p_{13}$ is projective of relative dimension $d_T$, so its
pushforward lowers the degree of the product to $d_S+e+s$. For a third
correspondence $\gamma$ from $W$ to $V$, pull the inner pushforward in
either parenthesization back along the projection that adds the fourth
factor. Smooth base change and the projection formula express both results
on $S\times T\times W\times V$ as
\[
 (p_{14})_*(p_{12}^*\alpha\cdot p_{23}^*\beta\cdot p_{34}^*\gamma).
\]
For $\alpha\circ\delta_S$, the pullback $p_{12}^*\delta_S$ is the
pushforward of $1$ along $i=\Delta_S\times\mathrm{id}_T$. The projection
formula reduces the composite to $(p_{13}i)_*(p_{23}i)^*\alpha=\alpha$,
since both composites are the identity on $S\times T$.
Using $\mathrm{id}_S\times\Delta_T$ gives $\delta_T\circ\alpha=\alpha$.
\end{proof}

\subsubsection*{The category of motives.}
Start with the generators \(M_G(S)(m)\) for \(m\in\mathbb Z\). Set
\[
 \operatorname{Hom}(M_G(S)(m),M_G(T)(n))
 =\operatorname{Corr}_{G,\mathrm h}^{m-n}(S,T)
\]
and allow finite direct sums. Composition is the
one above, extended to matrices on finite sums. Define
$\mathsf{Mot}_G^{\mathrm{h}}(F)$ to be its idempotent completion. Thus an object
is a finite sum of twisted generators equipped with a projector on that
sum. For single generators write $(S,p,m)$ for the image of
$p\in\operatorname{Corr}_{G,\mathrm{h}}^{0}(S,S)$, $p\circ p=p$. Explicitly,
\[
 \operatorname{Hom}\bigl((S,p,m),(T,q,n)\bigr)
 = q\circ \operatorname{Corr}_{G,\mathrm{h}}^{m-n}(S,T)\circ p .
\]
The identity of $(S,p,m)$ is $p$. The motive of $S$ is
$M_G(S)=(S,\delta_S,0)$. An equivariant morphism $f:S\to T$ induces
$M_G(T)\to M_G(S)$ by its transposed graph
$(f,\mathrm{id}_S)_*1_S$. Indeed, the two graph conditions for
composable morphisms intersect transversely in the triple product, and
projection onto the outer factors identifies their intersection with the
transposed graph of the composite.

\subsubsection*{Tensor product and twists.}
The tensor product is induced by products of varieties and exterior
products of correspondences, with the factors reordered to group the
sources and targets. Here \(\alpha\boxtimes\beta=p_1^*\alpha\cdot p_2^*\beta\).
At stage \(m\) the mixed quotient of a product is a fibre product
over \(P_m/G\). The projections used in composition are smooth and
projective. Consequently, for two such projections \(a,b\), smooth
base change along the projection adding the other factor, followed by
the projection formula, gives
\[
 (a\times b)_*(u\boxtimes v)=a_*u\boxtimes b_*v
\]
by factoring through \(a\times\id\) and \(\id\times b\).
This proves the interchange law at each stage and hence in the limit. In particular,
$p\boxtimes q$ is a projector and
\[
 (S,p,m)\otimes(T,q,n)=(S\times T,p\boxtimes q,m+n).
\]
The unit is $\mathbf 1=M_G(\operatorname{Spec} F)$ and the $n$-th Tate twist is
tensoring with $\mathbf 1(n)$. In this convention the definition gives
\[
 \operatorname{Hom}(\mathbf 1,M_G(S)(-n))=\hG^n(S),
 \qquad \operatorname{End}(\mathbf 1)=\hG^0(F).
\]
For $\mathrm{h}=\mathrm{CH}$ this construction gives graded equivariant Chow motives.
For another account of equivariant correspondences and their idempotent
completion, see \cite[\S2]{CNZ}.

For the hyperplane decomposition, write $G\text{-Mot}$ for the
full additive, idempotent-complete subcategory generated by these objects
with $m\geq 0$. Thus
\[
 \operatorname{Hom}\bigl(M_G(S)(m),M_G(T)(n)\bigr)
 =\hG^{d_S+m-n}(S\times T).
\]
We write $\mathbb Z_G(m)=M_G(\mathrm{pt})(m)$, $\mathbb Z_G=\mathbf 1$,
and $\operatorname{Hom}^k(M,N)=\operatorname{Hom}(M(k),N)$.

We then have the following analogue of the Manin identity principle \cite[\S\S3, 5]{Ma68}:

\begin{lem}\label{lem:idpr}
Let \(M,N\) be objects of \(G\text{-Mot}\), and let
\(
\psi \in \operatorname{Hom}(M,N).
\)
Assume that for every smooth projective \(G\)-variety \(S\) and every integer \(m\ge 0\), the induced map
\[
\psi_{S,m} \colon
\operatorname{Hom}(M_G(S)(m),M)
\longrightarrow
\operatorname{Hom}(M_G(S)(m),N),\qquad \gamma\mapsto\psi\circ\gamma,
\]
is an isomorphism. Then \(\psi\) is an isomorphism.
\end{lem}

\begin{proof}
Every object of \(G\text{-Mot}\) is a direct summand of a finite direct sum of objects \(M_G(S)(m)\), so \(\psi_*\colon\operatorname{Hom}(A,M)\to\operatorname{Hom}(A,N)\) is an isomorphism for every object \(A\). Taking \(A=N\), we find \(\chi\in\operatorname{Hom}(N,M)\) with \(\psi\circ\chi=\id_N\). Then \(\psi\circ(\chi\circ\psi)=\psi=\psi\circ\id_M\), and injectivity of \(\psi_*\) for \(A=M\) gives \(\chi\circ\psi=\id_M\).
\end{proof}

Let
\[
x=i^*(H_X)\in \hG^1(Y), \qquad f=\pi\circ i\colon Y\to B, \qquad g\colon Y_Z\to Z.
\]
Similar to \cite{Ma68} we consider the following correspondences, where \(\Delta_Y\colon Y\to Y\times Y\) is the diagonal:
\[
\begin{aligned}
c_x&:=\Delta_{Y*}(x) \in \operatorname{Hom}^1(M_G(Y),M_G(Y)),\\
c_f&:=(f,\id_Y)_*(1) \in \operatorname{Hom}(M_G(B),M_G(Y)),\\
c_g&:=(g,\id_{Y_Z})_*(1) \in \operatorname{Hom}(M_G(Z),M_G(Y_Z)),\\
c_j^t&:=(\id_{Y_Z},j)_*(1) \in \operatorname{Hom}^r(M_G(Y_Z),M_G(Y)).
\end{aligned}
\]
Under the identifications above they act by (with \(p_Y\colon S\times Y\to Y\) the projection)
\[
\begin{aligned}
c_x\circ\gamma&=p_Y^*(x)\cdot\gamma, & c_f\circ\gamma&=(\id_S\times f)^*\gamma,\\
c_g\circ\gamma&=(\id_S\times g)^*\gamma, & c_j^t\circ\gamma&=(\id_S\times j)_*\gamma .
\end{aligned}
\]
Indeed, for a graph \(h\colon V\to A\times B\) and a class \(v\)
on \(V\), smooth base change along \(p_{23}\) and the projection
formula give
\[
 (h_*v)\circ\gamma
 =(\id_S\times h_B)_*
   \bigl((\id_S\times h_A)^*\gamma\cdot p_V^*v\bigr),
\]
where \(h_A,h_B\) are the two components and \(p_V\colon S\times V\to V\).
Taking the diagonal or the indicated graphs gives the four identities.
Let \(c_x^{(a)}\) denote the \(a\)-fold composite of \(c_x\) (with the appropriate twists and \(c_x^{(0)}=\delta_Y\)), which is an element of \(\operatorname{Hom}^a(M_G(Y),M_G(Y))\) such that \(c_x^{(a)}\circ\gamma=p_Y^*(x^a)\cdot\gamma\). Write \(c(k)\) for the correspondence \(c\) with both source and target twisted by \(k\). For \(0\le a\le r-1\) we define
\[
\psi_a = c_x^{(a)} \circ c_f(a)
\in
\operatorname{Hom}(M_G(B)(a),M_G(Y)),
\]
\[
\psi_Z = c_j^t \circ c_g(r)
\in
\operatorname{Hom}(M_G(Z)(r),M_G(Y)).
\]

We then obtain a morphism
\[
\psi \colon
M :=
\bigoplus_{a=0}^{r-1} M_G(B)(a)\oplus M_G(Z)(r)
\longrightarrow
M_G(Y),
\]
given by
\[
\psi=(\psi_0,\dots,\psi_{r-1},\psi_Z).
\]

For a smooth projective pure-dimensional \(G\)-variety \(S\) and \(m\ge0\), set \(n:=\dim S+m\). There are canonical isomorphisms
\[
\operatorname{Hom}(M_G(S)(m),M)
=
\bigoplus_{a=0}^{r-1}
\hG^{\,n-a}(S\times B)
\oplus
\hG^{\,n-r}(S\times Z),
\]
\[
\operatorname{Hom}(M_G(S)(m),M_G(Y))
=
\hG^{\,n}(S\times Y),
\]
and by the formulas above the induced map \(\psi_{S,m}\) is
\[
(\gamma_0,\ldots,\gamma_{r-1},\delta)\longmapsto
\sum_{a=0}^{r-1}p_Y^*(x^a)\cdot(\id_S\times f)^*\gamma_a+(\id_S\times j)_*(\id_S\times g)^*\delta .
\]
Since \(x^a\,f^*(\alpha)=i^*\bigl(\pi^*(\alpha)H_X^a\bigr)\), this is exactly the map of Remark~\ref{rem:graded} in degree \(n\), obtained after base change by \(S\).

For each smooth projective \(S\in\Gvar\), the exterior tensor product of linearized ample line bundles on \(S\) and \(B\) is ample and linearized for the diagonal action. Thus the data \((S\times B,\,p_2^*\EE,\,p_2^*s)\), where \(p_2\colon S\times B\to B\) is the projection, again satisfy all the assumptions of Section~\ref{sec:setup} (the section \(p_2^*s\) is \(G\)-invariant and regular, with zero locus \(S\times Z\)). The associated varieties are \(S\times X\), \(S\times Y\), \(S\times Z\) and \(S\times Y_Z\). Applying the finite-stage proof of Theorem~\ref{prop:equivariant-chow-computations} to the diagonal action on \(S\times B\) gives the graded formula of Remark~\ref{rem:graded} for these products, and so \(\psi_{S,m}\) is an isomorphism for every \(S\) and \(m\). Combining this with the identity principle of Lemma~\ref{lem:idpr}, we obtain the following equivariant analogue of \cite[Cor.~3.4]{Ji23}.

\begin{cor}[A relative hyperplane decomposition formula]\label{cor:equivariant-psi-isomorphism}
The morphism
\[
\psi \colon
\bigoplus_{a=0}^{r-1} M_G(B)(a)\oplus M_G(Z)(r)
\longrightarrow
M_G(Y)
\]
is an isomorphism.
\end{cor}

\paragraph{Projective bundles.}
We record the motivic projective bundle formula used in the examples.
For a \(G\)-equivariant bundle \(V\) of rank \(d+1\) over a smooth
projective \(G\)-variety \(A\) as above, put \(p\colon\PP(V)\to A\)
and \(\eta=c_1^G(\OO(1))\). Then
\[
 \bigoplus_{a=0}^{d}M_G(A)(a)\xrightarrow{\ \sim\ } M_G(\PP(V)),
 \qquad\text{with components }c_\eta^{(a)}\circ c_p(a).
\]
Indeed, applying \(\operatorname{Hom}(M_G(S)(m),-)\) gives exactly
Proposition~\ref{prop:pbt} for the pullback of \(V\) to \(S\times A\)
in degree \(d_S+m\). Lemma~\ref{lem:idpr} applies. We write \(M\)
for the motive constructed with the trivial group and take the motive
of the empty scheme to be zero.

\begin{ex}[A quadric summand]\label{rem:quadric-summand}
Let \(N\ge3\) and \(Q=\{q=0\}\subset\PP^{N-2}\) be a smooth projective quadric.
Embed \(\PP^{N-2}\) in \(B=\PP^N\) by \(x_{N-1}=x_N=0\).
With \(G=\{1\}\), the section \(s=(x_{N-1},x_N,q)\) of
\(\EE^\vee=\OO(1)^{\oplus2}\oplus\OO(2)\) cuts out \(Q\) transversely.
The associated hyperplane section \(Y\subset\PP_B(\EE)\) therefore satisfies
\[
M(Y)\simeq M(\PP^N)\oplus M(\PP^N)(1)\oplus M(Q)(2).
\]
The first two terms split into Tate motives. With integral Chow coefficients,
an anisotropic \(Q\) has no zero-cycle of degree one by Springer's theorem
\cite{EKM08}. Thus \(M(Q)(2)\) is non-Tate by the unit-summand argument in
Example~\ref{ex:twisted-incidence-dec} below. Suppose further that \(\operatorname{char}F\ne2\) and \(q\) is a
neighbour of an anisotropic Pfister form \(\rho\). Over any extension,
\(q\) is isotropic precisely when \(\rho\) is isotropic. Indeed, an
isotropic Pfister form is hyperbolic and the neighbour has more than
half its dimension. Thus \cite[Thm.~4.15 with \(l=0\)]{Vi04} identifies
a summand of \(M(Q)\) with the indecomposable summand of the Pfister
quadric starting in degree zero, namely the Rost motive by
\cite[Thm.~3.12]{Vi04}. Its twist by two occurs in \(M(Y)\).
\end{ex}

\begin{ex}[A twisted incidence correspondence, continued]\label{ex:twisted-incidence-dec}
For the action of \(G=\mathrm{PGL}_1(D)\) in Example~\ref{ex:twisted-incidence},
we have \(r=p-2\) and \(Z=\Delta_S\simeq S\) equivariantly. Hence
Corollary~\ref{cor:equivariant-psi-isomorphism} gives
\[
M_G(Y)\simeq\bigoplus_{a=0}^{p-3}M_G(S\times S)(a)\ \oplus\ M_G(S)(p-2).
\]
The inclusion of the last summand is induced by \(j_*g^*\), where
\(g\colon Y_Z\to\Delta_S\) and \(j\colon Y_Z\hookrightarrow Y\).
For instance, when \(p=5\) the formula reads
\[
M_G(Y)\simeq M_G(S\times S)\oplus M_G(S\times S)(1)
        \oplus M_G(S\times S)(2)\oplus M_G(S)(3).
\]

Applying the corollary with the trivial group and integral Chow
coefficients gives a non-Tate diagonal summand. Indeed, the residue field of every closed point of \(S\) splits
\(D\), so every zero-cycle on \(S\) has degree divisible by \(p\). If \(M(S)\)
were a sum of Tate motives, comparison over a splitting field with \(M(\PP^{p-1})\)
would give a copy of the unit motive in \(M(S)\). The corresponding inclusion
and retraction would yield a zero-cycle of degree one on \(S\).
\end{ex}

\begin{ex}[Twisted Milnor hypersurfaces, continued]\label{ex:milnor-dec}
We return to the hyperplane sections of Example~\ref{ex:milnor}. In the twisted case, Corollary~\ref{cor:equivariant-psi-isomorphism} with \(G=T\) gives
\[
M_T(Y)\simeq \bigoplus_{a=0}^{n-3}M_T(\mathrm{SB}(A))(a)\ \oplus\ M_T(\operatorname{Spec}L)(n-2),
\]
for any oriented theory \(\mathrm{h}\) as above. Applying the corollary with the trivial group gives the ordinary motivic decomposition. For \(\mathrm{h}=\mathrm{CH}\) this proves the decomposition over \(F\) without the possible phantom summand in \cite[\S1.2]{XZ24}. For \(n=3\), \(Y\) is a twisted del Pezzo surface of degree \(6\) and \(r=1\), so this is the blow-up formula, cf.\ \cite[Rem.~3]{XZ24}.

For a general \(\varphi\in A\) as in Example~\ref{ex:milnor}, with \(L=F[\varphi]\) étale of degree \(n\), we likewise obtain
\[
M(Y_A)\simeq\bigoplus_{a=0}^{n-3}M(\mathrm{SB}(A))(a)\ \oplus\ M(\operatorname{Spec}L)(n-2).
\]
For split \(A=\operatorname{End}(V)\) and \(L\) a product of copies of one finite Galois extension of \(F\), the Chow specialization recovers Marth’s formula \cite[Thm.~1.1]{Ma25}. Here the formula applies to every étale \(F[\varphi]\) of degree \(n\).

In the split equivariant case, Corollary~\ref{cor:equivariant-psi-isomorphism} gives
\[
M_T(Y)\simeq\bigoplus_{a=0}^{n-3}M_T(\PP^{n-1})(a)\ \oplus\ \mathbb Z_T(n-2)^{\oplus n}.
\]
As a check, the number of Tate summands in the ordinary decomposition is \(n(n-2)+n=n(n-1)\). For \(n=3\) this equals \(6\), the topological Euler characteristic of a del Pezzo surface of degree \(6\).
\end{ex}

\begin{rem}\label{rem:milnor-equivariant}
In the split equivariant case of Example~\ref{ex:milnor}, Theorem~\ref{prop:equivariant-chow-computations} and Remark~\ref{rem:graded} compute \(\hT(Y)\) for every theory \(\mathrm{h}\) as above, not only for Chow groups. Let \(\xi=c_1^T(\OO_{\PP^{n-1}}(1))\), let \(p_1,\ldots,p_n\) be the \(T\)-fixed points of \(\PP^{n-1}\), and let \(Y_{p_l}=f^{-1}(p_l)=\pi^{-1}(p_l)\simeq\PP^{n-2}\) be the corresponding fibres of \(Y\), since these points lie in \(Z\). Since \(\hT(\PP^{n-1})\) is free over \(\hT(\mathrm{pt})\) with basis \(1,\xi,\ldots,\xi^{n-1}\), the group \(\hT(Y)\) is a free \(\hT(\mathrm{pt})\)-module of rank \(n(n-1)\) with basis
\[
x^a f^*(\xi^k)\quad(0\le a\le n-3,\ 0\le k\le n-1),\qquad [Y_{p_l}]=j_*(1_{Y_{p_l}})\quad(1\le l\le n).
\]
For instance, the \(T\)-equivariant algebraic cobordism \(\Omega_T(Y)\) is free of rank \(n(n-1)\) over \(\Omega_T(\mathrm{pt})\). As a consistency check, the \(T\)-fixed points of \(X\) are the flags \([ij]=(\langle e_i\rangle\subset\langle e_1,\ldots,\widehat{e_j},\ldots,e_n\rangle)\), \(i\neq j\). Since the matrix defining \(s\) is diagonal, it maps \(e_i\) into \(\langle e_i\rangle\), so all \(n(n-1)\) of them lie in \(Y\), and \(|Y^T|\) equals the rank. In \cite{XZ24}, the equivariant Chow group \(\mathrm{CH}_T(Y)\) was instead described by localization to \(Y^T\); here the module structure and an explicit basis come directly from the decomposition, uniformly in \(\mathrm{h}\).
\end{rem}

\begin{ex}[The Cayley Grassmannian, continued]\label{ex:cayley-dec}
In Example~\ref{ex:cayley} the projection \(Y\to B=\operatorname{Gr}(4,V)\)
has \(r=3\). Corollary~\ref{cor:equivariant-psi-isomorphism} therefore gives
\[
M_G(Y)\simeq M_G(B)\oplus M_G(B)(1)\oplus M_G(B)(2)
             \oplus M_G(\operatorname{CG}(\mathbb O))(3).
\]
The inclusion of the Cayley Grassmannian summand is induced by \(j_*g^*\),
where \(g\colon Y_Z\to Z\) is the bundle of three-planes in
\(\mathcal U|_Z\) and \(j\colon Y_Z\hookrightarrow Y\).

The second projection sends a flag to its three-plane and has image the
Pl\"ucker hyperplane section
\[
H_\varphi=\{L\in\operatorname{Gr}(3,V)\mid\varphi|_L=0\}.
\]
For each such \(L\), the four-planes \(W\) containing it correspond to
lines \(W/L\subset V/L\). Writing \(\mathcal Q\) for the universal
quotient on \(\operatorname{Gr}(3,V)\), we obtain a \(G\)-equivariant
isomorphism \(Y\simeq\PP_{H_\varphi}(\mathcal Q|_{H_\varphi})\).
In particular \(H_\varphi\) is smooth, since this projective bundle
is smooth over \(F\) and its projection is smooth and surjective.
As \(\mathcal Q\) has rank four, the equivariant projective bundle
formula gives a second decomposition over \(F\),
\[
M_G(Y)\simeq\bigoplus_{i=0}^{3}M_G(H_\varphi)(i).
\]
\end{ex}

\begin{ex}[Hyperplane sections of three families of planes]\label{ex:planes-dec}
In Examples~\ref{ex:spin-trace}, \ref{ex:albert} and~\ref{ex:freudenthal},
the rank-three bundle \(\EE\) on \(B\) defines a family of planes
\(\Pi_b=\PP(\EE_b)\) in a fixed projective space. Restricting the invariant
linear form to these planes gives the transverse section of \(\EE^\vee\).
Its zero scheme \(Z\) parametrizes the planes contained in the hyperplane.
The fibre \(Y_b\) is a line off \(Z\) and the whole plane over \(Z\).
Taking \(r=2\) in Corollary~\ref{cor:equivariant-psi-isomorphism} gives
\[
M_G(Y)\simeq M_G(B)\oplus M_G(B)(1)\oplus M_G(Z)(2).
\]
The inclusion of the last summand is induced by \(j_*g^*\), where
\(g\colon\PP_Z(\EE|_Z)\to Z\) is the plane bundle and
\(j\colon\PP_Z(\EE|_Z)\hookrightarrow Y\).

For \(G=\operatorname{Spin}(A,\sigma)\), \(B=\mathrm{SB}_2(A)\) and
\(Z\) parametrizes isotropic right ideals of reduced dimension two.
When \(\deg A=8\), this contributes
\(M_G(\operatorname{Par}_2(G))(2)\).
For \(G=\operatorname{Aut}(J)\) of type \(F_4\), \(B=F_2(C)\) for the
Cayley plane \(C\), and \(Z=F_2(H)\) for its trace-zero section \(H\),
which is a twisted form of \(F_4/P_4\). For \(G=\operatorname{Isom}(J,N)\) of type \(E_6\),
\(B=F_2(D)\) for the Freudenthal variety \(D\), and \(Z=F_2(H)\) for
the section \(\alpha=\beta\) compactifying \(N(x)=1\).
\end{ex}

\begin{ex}[The infinitesimal action in types \(E_7\) and \(E_8\), continued]\label{ex:exceptional-action-dec}
In Example~\ref{ex:exceptional-action} put \(d=\dim D\) and
\(m=\dim\mathfrak g\). Taking \(r=d-1\) in
Corollary~\ref{cor:equivariant-psi-isomorphism} gives
\[
M_G(Y)\simeq\bigoplus_{i=0}^{d-2} M_G\bigl(D\times\PP(\mathfrak g)\bigr)(i)
\ \oplus\ M_G\bigl(\PP_D(\mathcal P)\bigr)(d-1).
\]
The kernel bundle \(\mathcal P\) has rank \(m-d\), so the projective
bundle formula identifies the last summand with
\(\bigoplus_{k=d-1}^{m-2}M_G(D)(k)\). In the two cases the twists are
\[
\begin{array}{c|cc|c|c}
\text{type of }G & d & m & \operatorname{rk}\mathcal P &
   \text{twists }k\text{ of }M_G(D)\text{ in the last summand}\\ \hline
E_7 & 27 & 133 & 106 & 26,\ldots,131\\
E_8 & 57 & 248 & 191 & 56,\ldots,246
\end{array}
\]
\end{ex}

\subsection*{\it Rost nilpotence}
In the rest of this section \(\mathrm{h}=\mathrm{CH}\) and \(G=\{1\}\), so that \(G\text{-Mot}\) is the category of effective Grothendieck--Chow motives over \(F\). Following \cite[Def.~3.1(b)]{Gi25}, we say that the \emph{strong Rost nilpotence principle} holds for a motive \(M\) over \(F\) if for every field extension \(l/F\) the kernel of the restriction
\[
\mathrm{res}_{l/F}\colon \operatorname{End}_F(M)\to\operatorname{End}_l(M_l)
\]
is a nilpotent ideal. It holds for \(M\) if and only if it holds for \(M(i)\), since \(\operatorname{End}(M(i))=\operatorname{End}(M)\) compatibly with restrictions.

\begin{cor}\label{cor:RN}
In the setting of Section~\ref{sec:setup} with \(G=\{1\}\), assume that the strong Rost nilpotence principle holds for \(M(B)\) and \(M(Z)\). Then it holds for \(M(Y)\).
\end{cor}

\begin{proof}
By Corollary~\ref{cor:equivariant-psi-isomorphism}, \(M(Y)\simeq\bigoplus_{a=0}^{r-1}M(B)(a)\oplus M(Z)(r)\). Each summand satisfies the strong Rost nilpotence principle by assumption, hence so does their direct sum by \cite[Thm.~3.3]{Gi25}.
\end{proof}

\begin{ex}\label{ex:RN}
In Example~\ref{ex:milnor-dec} (including the case of a general \(\varphi\)), \(B=\mathrm{SB}(A)\) is a projective homogeneous variety, so the strong Rost nilpotence principle holds for \(M(B)\) by \cite[\S4.1]{Gi25}, using the decomposition of \cite{CGM05}; and \(Z=\operatorname{Spec}L\) is zero-dimensional, so it holds for \(M(Z)\) by \cite[Lem.~1]{CMZ}. By Corollary~\ref{cor:RN}, the strong Rost nilpotence principle holds for \(M(Y_A)\). This recovers \cite[Thm.~4]{CMZ} directly, without the generic-point argument of \cite[Lem.~3]{CMZ}, which was needed there because the decomposition of \cite{XZ24} was only known up to phantoms. Similarly, in Example~\ref{rem:quadric-summand} the strong Rost nilpotence principle holds for \(M(\PP^N)\) and for \(M(Q)\) by \cite[\S4.1]{Gi25} when the quadric has positive dimension, and by the zero-dimensional case otherwise, so it holds for \(M(Y)\) by Corollary~\ref{cor:RN}.
\end{ex}

\end{document}